\documentclass[11pt]{article}
\usepackage[letterpaper,margin=1.1in]{geometry}
\usepackage[T1]{fontenc}
\usepackage{lmodern,amsmath,amssymb,amsthm,microtype,enumitem,booktabs,graphicx,tikz,xurl}
\usepackage[hypertexnames=false,colorlinks=true,linkcolor=blue,citecolor=blue,urlcolor=black]{hyperref}
\newtheorem{theorem}{Theorem}[section]
\newtheorem{lemma}[theorem]{Lemma}
\newtheorem{corollary}[theorem]{Corollary}
\newcommand{\SPS}{\operatorname{SPS}}
\newcommand{\diag}{\operatorname{diag}}
\newcommand{\supp}{\operatorname{supp}}
\newcommand{\F}{\mathbb F_2}
\newcommand{\T}{^{\mathsf T}}
\newcommand{\del}{\mathbin{\backslash}}
\setlist{itemsep=3pt,topsep=4pt}
\allowdisplaybreaks[2]
\newtheorem{observation}[theorem]{Observation}
\theoremstyle{definition}
\newtheorem{definition}[theorem]{Definition}
\newcommand{\First}{\operatorname{First}}
\newcommand{\Last}{\operatorname{Last}}
\newcommand{\LCS}{\operatorname{LCS}}
\newcommand{\M}{\mathcal M}
\newcommand{\Rgraph}{\mathcal R}
\title{\vspace*{-31pt}An irreducible Markov chain on most parsimonious reversal\\
sorting scenarios with large Metropolis--Hastings ratio}
\author{Bowen Li$^1$ \qquad Istv\'an Mikl\'os$^{1,2,3}$ 
}
\date{\small $^1$Budapest Semesters in Mathematics, 1071 Budapest, Bethlen G. t\'er 2, Hungary\\
$^2$R\'enyi Institute, 1053 Budapest, Re\'altanoda u. 13--15, Hungary\\
$^3$SZTAKI, 1111 Budapest, L\'agym\'anyosi u. 11, Hungary}

\hypersetup{pdftitle={An irreducible Markov chain on most parsimonious reversal sorting scenarios with large Metropolis--Hastings ratio},pdfauthor={Bowen Li, Istv\'an Mikl\'os 
}}
\begin{document}
\maketitle

\begin{abstract}
Sampling the most parsimonious reversal sorting scenarios of a signed permutation is
a basic step in statistical studies of genome rearrangement. The Markov chain based
on partial importance sampling can mix torpidly, because its Metropolis--Hastings
ratio can decay exponentially with the size of the genome. For signed
permutations arising in the infinite site model, the most parsimonious reversal sorting
scenarios are in bijection with the successful pressing sequences of a black-and-white graph
whose adjacency matrix has full rank over $\F$. We prove the 4-reversal conjecture for
pressable black-and-white graphs, in the following stronger form. Any successful pressing
sequence can be transformed into any other one by a series of perturbations, each moving
at most two vertices and at most one block of at most two consecutive vertices to new positions,
so that all intermediate sequences are successful.
We deduce the pressing game conjecture for graphs of arbitrary rank, where
the sets of pressed vertices may differ.
For $n\ge2$ reversals we obtain an irreducible Markov chain
with $14\binom n2$ proposal descriptions. For the uniform distribution the
Metropolis--Hastings ratio is one on every proposed transition between distinct scenarios.

The proof is an induction on the number of vertices. Sequences that share a proper
prefix set are connected by induction. In a smallest counterexample we
choose the first vertex $x$ of one sequence and the last vertex $t$ of a sequence
in another component so as to minimize the number of vertices in the all-white
components left after pressing $x$ and deleting $t$. We also prove that the relation
of sharing a nonempty proper prefix set generates at most two equivalence classes.
We show that the 4-reversal conjecture
fails if 4 is replaced by 3, even for simplified overlap graphs of permutations from
the infinite site model.
\end{abstract}

\section{Introduction}

In his seminal work in the second half of the 19th century, Gregor Mendel studied the inheritance
of different traits~\cite{ref22}. He hypothesized that for each trait one genetic factor, or allele, is inherited
from each parent. The alleles might interact, and the dominant one is expressed as a phenotype.
For example, crossing a plant with two alleles of the purple (dominant) flower colour with a
plant with two alleles of the white (recessive) flower colour yields only purple offspring, while
in the second generation the purple:white ratio among the offspring is $3:1$. Mendel's third
principle of heredity, the law of independent assortment, says that alleles of different traits are
inherited independently. As a consequence, for two traits with dominant--recessive phenotypes,
the offspring in the second generation show a $9:3:3:1$ segregation of the dominant--dominant,
dominant--recessive, recessive--dominant and recessive--recessive pairs of phenotypes~\cite{ref22,ref7}.

In the early 20th century, exceptions to this rule were found. These findings led to the
concept of genetic linkage, the deviation from the independent segregation of traits. Alfred
Sturtevant, a student of Thomas Hunt Morgan, started to construct linkage maps that show
the linkage relations of genetic factors. Genetic factors belonging to a common linkage group
can be mapped along a straight line, and the distance between two factors reflects their linkage,
that is, how much deviation from the $9:3:3:1$ segregation is observed. In 1921, Sturtevant
reported that two factors of \emph{Drosophila melanogaster} and \emph{Drosophila simulans} have different
orders on their linkage maps relative to a third factor~\cite{ref27}. He hypothesized that this might be
due to a mutation that inverted a segment of the linkage map carrying the genetic factors. This
hypothesis was confirmed by Sturtevant and Plunkett~\cite{ref29}, who found and mapped a further
gene on the linkage map. It is remarkable that all these results were obtained by counting
offspring in breeding experiments: the cytological mapping of genetic factors onto chromosomes
was introduced by Painter only in 1933~\cite{ref26}.

By 1937, genetic maps of several \emph{Drosophila} species were available~\cite{ref30,ref14}. The ambitious
goal was to infer the evolutionary relationships of \emph{Drosophila} species by computing the number
of inversions needed to transform the gene order of one species into the gene order of another.
Sturtevant and Tan concluded that ``the mathematical properties of series of letters subjected to
the operation of successive inversions do not appear to be worked out''~\cite{ref30}. In 1941, Sturtevant
and Novitski~\cite{ref28} also wanted to compute ``the minimum number of successive inversions required
to reduce it to the ordinal sequence chosen as `standard' ''. They concluded that ``for numbers
of loci\footnote{Loci is the plural of \emph{locus}, Latin for position. Geneticists call the positions of the genetic factors on a linkage map \emph{loci}.} above nine the determination of this minimum number proved too laborious, and too
uncertain, to be carried out.''

The computational problem of rearranging genomes in a most parsimonious way was rediscovered at the end of the 20th century, and the first polynomial running time algorithm for signed permutations is due to
Hannenhalli and Pevzner~\cite{ref16}. Bioinformaticians call the problem \emph{sorting by reversals}, since ``inversion'' denotes a different operation in computer science. A solid theory of sorting by reversals
has been developed, and the focus gradually shifted from finding one solution quickly~\cite{ref4,ref2,ref31}
to the statistical analysis of the possible sorting scenarios~\cite{ref1,ref20,ref6,ref13}. A commonly used
technique to explore a complicated solution space is Markov chain Monte Carlo~\cite{ref23,ref18}, and
such methods have been developed for genome rearrangements by several authors~\cite{ref19,ref24,ref15}.
Despite some success, these methods do not scale well with the size of the genomes, as the
mixing time of the Markov chains seems to grow exponentially with the size of the genomes~\cite{ref13}.
Miklós, Mélykúti and Swenson proved that the Markov chain based on partial importance sampling is indeed torpidly mixing on
the space of most parsimonious reversal sorting scenarios~\cite{ref25}. The torpid mixing is due to small
acceptance ratios in the Metropolis--Hastings algorithm (also called Metropolis--Hastings ratios): there exist a $c>1$ and a series of signed permutations of length $n\to\infty$ such that the inverse
of the Metropolis--Hastings ratio is $\Omega(c^n)$. The small acceptance ratios are caused by the need
to resample large parts of the current sorting scenario.

The same paper~\cite{ref25} proposed a different way to perturb the sorting scenarios in the Markov
chain. Such perturbations change the current sorting scenario in a constant number (at most 4) of steps, and there are only polynomially many possibilities for each step. If the inverse perturbations are also allowed and the proposals and the target distribution are uniform, the acceptance ratios of such a Markov chain are large: the inverse of the Metropolis--Hastings ratio is bounded by a
polynomial of the number of loci of the genome to be sorted. However, it could
only be conjectured that a Markov chain with such perturbations is irreducible, that is, that
any sorting scenario is accessible from any other one by a series of such perturbations. This
conjecture was posed for hurdle-free permutations and is known as the
\emph{4-reversal conjecture}. The related \emph{pressing game conjecture} has been proved
for linear graphs (paths)~\cite{ref5}.

The pressing game itself has attracted further attention. Cooper and Davis~\cite{ref8} gave several
linear-algebraic and graph-theoretic characterizations of successful pressing sequences; in particular, an ordering of all vertices is successful exactly when all leading principal minors of the correspondingly
ordered adjacency matrix are nonzero over $\F$, which connects pressing sequences with Cholesky-type factorizations. Cooper and Whitlatch characterized and enumerated the uniquely pressable
graphs~\cite{ref11}, and pressing sequences have been studied in connection with posets~\cite{ref9} and over
arbitrary fields~\cite{ref10}.

In this paper we prove the 4-reversal conjecture for pressable black-and-white
graphs, that is, for graphs admitting a successful pressing sequence that presses
every vertex. In fact, we prove a stronger statement. We consider a Markov chain
that perturbs the current sorting scenario by moving at most two reversals and
at most one block of at most two consecutive reversals to new positions. Its
irreducibility on the sorting scenarios of the permutations that can arise
in the infinite site model~\cite{ref21} is equivalent to the connectivity of a
perturbation graph on the successful pressing sequences of the corresponding
black-and-white graphs, and we prove this connectivity (Theorem~\ref{thm:main}).
For a sequence of $n\ge2$ reversals it suffices to choose one of the $\binom n2$
intervals of length at least two and one of fourteen proposals for this interval.
We can do this in such a way that the Metropolis--Hastings ratio for the
uniform distribution is always one.

Our proof is by induction on the number of vertices. Suppose that we want
to connect two successful pressing sequences, the first starting with $x$
and the second ending with $t$. If we can find a successful pressing sequence
starting with $x$ and ending with $t$, then we are done. Indeed, keeping $x$
fixed we can connect the first sequence to this one by induction, and keeping
$t$ fixed we can connect this one to the second sequence. This is a special
case of the linking lemma (Lemma~\ref{lem:link}).

What can prevent us from starting with $x$ and ending with $t$? Suppose that
$x\ne t$. Press $x$ and delete $t$ without pressing it. The graph obtained
this way has full rank, but it may have all-white components. Let $F$ be
the union of their vertex sets. By the all-white reduction (Lemma~\ref{lem:white})
we can press the vertices of $F$ before $x$. We can also press them after $t$.
Thus we have two successful pressing sequences
\[
                 \sigma x\rho t \qquad\hbox{and}\qquad x\rho t\tau,
\]
where $\sigma$ and $\tau$ are orderings of $F$ and $\rho$ is the same
ordering of the vertices outside $F\cup\{x,t\}$ in both sequences. For instance, if $|F|=2$, we can pass from one sequence
to the other by moving the first two vertices to the end, possibly in the
opposite order.

Suppose now that the sequences starting with $x$ and those ending with
$t$ are in different components of the perturbation graph. Among such
pairs of distinct vertices choose $x,t$ so that $|F|$ is as small as
possible. Our main observation is that no successful pressing sequence
can then both start and end in $F$. Indeed, suppose that a successful
pressing sequence ends with $r\in F$. If we delete $r$ instead of $t$
after pressing $x$, then the vertices of $\rho t$ still induce a pressable
graph. Thus $F(x,r)\subseteq F\setminus\{r\}$, where $F(x,r)$ is defined
in the same way as $F=F(x,t)$. By minimality the sequences
ending with $r$ must be connected to those starting with $x$. Reversing
the sequences gives the analogous assertion at the other end.

In particular, we cannot press a nonempty proper subset of $F$ before $x$
and the rest after $t$. This leads to the comparison of the successful
pressing sequences of two rank-one perturbations $N+aa\T$ and $N+bb\T$
of a nonsingular alternating matrix $N$. Here $N$ is the adjacency matrix
on $F$ after pressing $x$, and the two perturbations describe the possible
orderings $\sigma$ and $\tau$, respectively. For $|F|\ge4$ we show that
the triple $(N,a,b)$ has one of four types.

The point is that we need not pass directly from $\sigma x\rho t$ to $x\rho t\tau$. We may
change either sequence by induction, keeping its first or its last vertex
fixed. In three of the four types this allows us to exchange the first two
and the last two vertices, leaving the entire sequence between them unchanged.
In the remaining type we can either exchange the two end vertices or move
a substring of length one or two past a possibly long sequence, in addition
to moving two vertices.

The paper is organized as follows. Section~\ref{sec:prelim} introduces reversals in
the infinite site model, black-and-white graphs and the pressing game, and states
the main results. Section~\ref{sec:basic} contains basic lemmas, among them facts
on rank-one perturbations of nonsingular alternating matrices.
Section~\ref{sec:induction} sets up the induction and makes the choice of $x,t$
described above. We determine the four types in Section~\ref{sec:types} and
complete the proof of the main theorem in Section~\ref{sec:finish}.
In Section~\ref{sec:classes} we show that the relation of sharing a nonempty
proper prefix set generates at most two equivalence classes.
Section~\ref{sec:check} describes the computational verification, and
Section~\ref{sec:discussion} concludes the paper.

\section{Preliminaries}\label{sec:prelim}

\subsection{Reversals in the infinite site model}

We model the order and orientation of genes along a chromosome by signed permutations.
When comparing two chromosomes of two different species, we may regard the order and
orientation of the genes on one of them as ``standard'' and denote it by $+1+2\ldots+n$
(if there are $n$ genes). To compare the two chromosomes, we transform the other
chromosome into the standard one by reversals and, following the principle of parsimony,
we look for the smallest number of reversals that achieves this. We assume that the two
chromosomes are related by the infinite site model~\cite{ref21}: reversals happen at a
constant rate in time, that is, as a Poisson process; the number of sites where reversals
can start or end tends to infinity, while the rate of a reversal with a fixed start and
end point decreases, so that in the limit a fixed expected number of reversals happens
on the whole chromosome in a given time interval. In the limiting model we
assume that, conditional on the preceding reversals, the two breakpoints of the
next reversal have a joint density. Consequently, almost surely no breakpoint is used
twice. Reversals might overlap, however, and finding a
shortest reversal sorting scenario is not a trivial task.

\begin{definition}
A \emph{signed permutation} of length $n$ is a permutation of $[n]$ in which each
number carries a sign $+$ or $-$. A \emph{reversal} takes a segment of consecutive
numbers and reverses the order of the numbers as well as the sign of each number in it.
A segment may consist of a single number; in that case the reversal changes its sign.

The input of the \emph{sorting by reversals} problem is a signed permutation, and the
output is a shortest series of reversals transforming it into $+1+2\ldots+n$. We call
such a series a \emph{shortest reversal sorting scenario} (or \emph{most parsimonious
scenario}). Its length is the \emph{reversal distance} $d_{\mathit{REV}}(\pi)$ of the
permutation $\pi$. A reversal that decreases the reversal distance is a \emph{sorting
reversal}.
\end{definition}

For example, reversing the segment $+3-6-4$ of the signed permutation $+5-2+3-6-4+1$
gives $+5-2+4+6-3+1$.

\begin{definition}
The \emph{graph of desire and reality} of a signed permutation $\pi$ of length $n$ is
the following drawn multigraph. Each $+i$ in $\pi$ is replaced by $2i-1\,2i$, and each $-i$ is replaced by $2i\,2i-1$. The resulting sequence is
framed by $0$ and $2n+1$. The vertices are these $2n+2$ numbers, drawn along a line
in this order. Starting with $0$, every second number is connected to the next one
by a straight edge along the line; these are the \emph{reality edges}. Each $2i$ is
connected to $2i+1$ by an arc ($i=0,1,\ldots,n$); these are the \emph{desire edges}.
We regard the graph as a drawn graph, so that we can speak about overlapping arcs.

Any reversal cuts two reality edges, reverses the segment between them and creates
two new reality edges. The vertices incident with reality edges are called
\emph{extremities}, and we say that a reversal \emph{acts on} the four extremities
incident with the two reality edges that it cuts.
\end{definition}

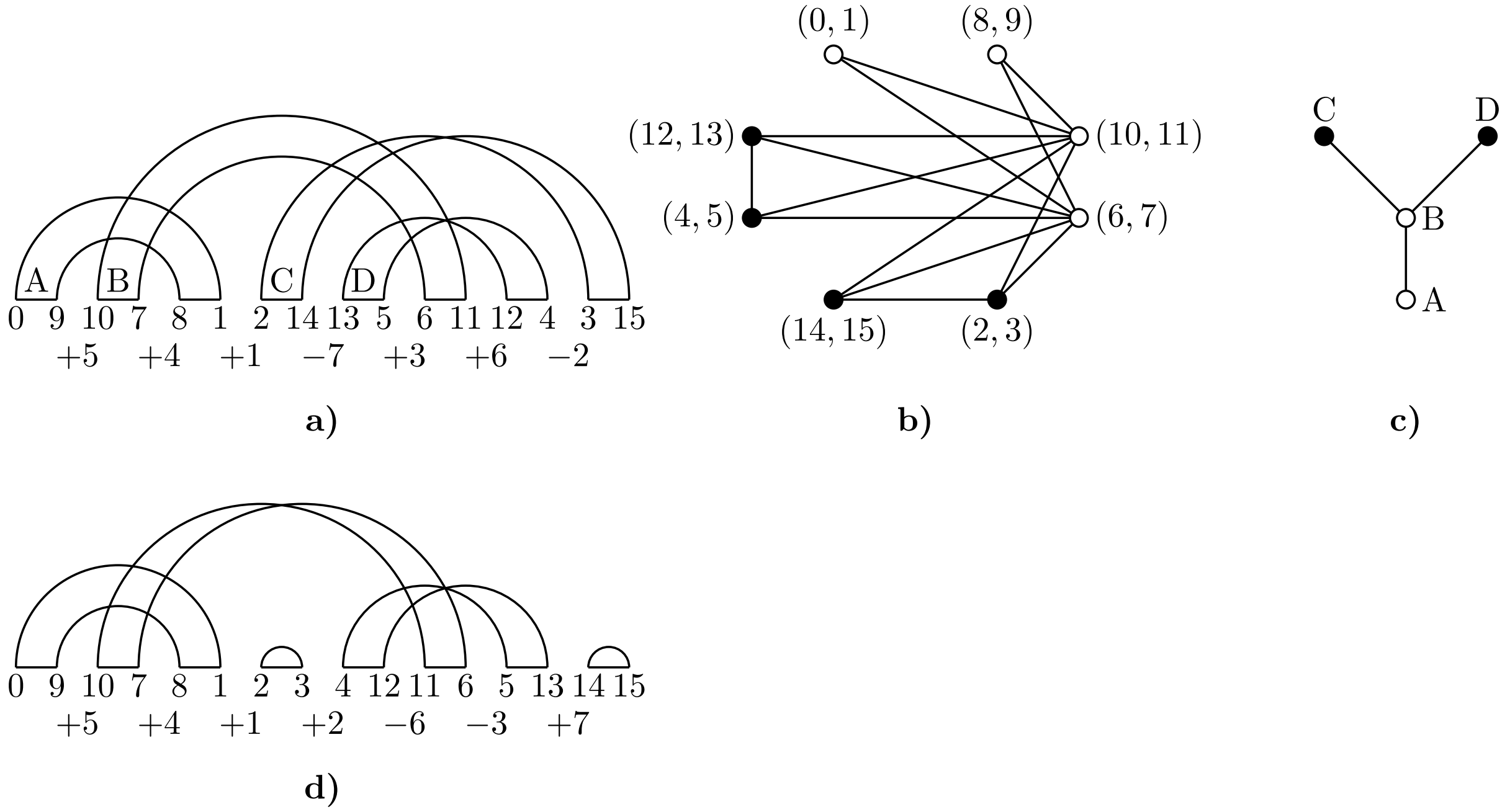
\begin{figure}[!htb]
\centering
\resizebox{\linewidth}{!}{%
\begin{tikzpicture}[x=12pt,y=12pt,font=\small,
    every node/.style={inner sep=1.2pt},line width=.65pt]
\foreach \level/\panel in {0/a,-9/d}{
  \begin{scope}[shift={(0,\level)}]
  \foreach \i in {0,2,...,14} \draw (\i,0)--({\i+1},0);
  \ifnum\level=0
    \foreach \i/\j in {0/5,6/14,9/13,3/10,1/4,2/11,8/12,7/15}
      \draw (\i,0) arc[start angle=180,end angle=0,radius={(\j-\i)*6pt}];
    \foreach \v [count=\i from 0] in {0,9,10,7,8,1,2,14,13,5,6,11,12,4,3,15}
      \node at (\i,-.45) {$\v$};
    \foreach \v [count=\i from 1] in {+5,+4,+1,-7,+3,+6,-2}
      \node at ({2*\i-.5},-1.4) {$\v$};
    \foreach \v/\i in {A/.5,B/2.5,C/6.5,D/8.5}
      \node at (\i,.48) {\v};
  \else
    \foreach \i/\j in {0/5,6/7,8/12,3/11,1/4,2/10,9/13,14/15}
      \draw (\i,0) arc[start angle=180,end angle=0,radius={(\j-\i)*6pt}];
    \foreach \v [count=\i from 0] in {0,9,10,7,8,1,2,3,4,12,11,6,5,13,14,15}
      \node at (\i,-.45) {$\v$};
    \foreach \v [count=\i from 1] in {+5,+4,+1,+2,-6,-3,+7}
      \node at ({2*\i-.5},-1.4) {$\v$};
  \fi
  \node at (7.5,-3) {\textbf{\panel)}};
  \end{scope}
}
\foreach \i/\a/\b in {0/20/6,4/24/6,6/18/4,5/26/4,2/18/2,3/26/2,7/20/0,1/24/0}
  \coordinate (v\i) at (\a,\b);
\foreach \i/\j in {0/3,0/5,1/3,1/5,1/7,2/3,2/5,2/6,3/4,3/6,3/7,4/5,5/6,5/7}
  \draw (v\i)--(v\j);
\foreach \i in {0,3,4,5} \draw[fill=white] (v\i) circle[radius=2.6pt];
\foreach \i in {1,2,6,7} \draw[fill=black] (v\i) circle[radius=2.6pt];
\foreach \i/\side in {0/above,4/above,6/left,2/left,5/right,3/right,7/below,1/below}{
  \pgfmathtruncatemacro{\firstnum}{2*\i}
  \pgfmathtruncatemacro{\secondnum}{2*\i+1}
  \node[\side=3pt] at (v\i) {$(\firstnum,\secondnum)$};
}
\node at (22,-3) {\textbf{b)}};
\draw (32,4)--(34,2)--(36,4) (34,2)--(34,0);
\foreach \a/\b/\name in {32/4/C,36/4/D}{
  \draw[fill=black] (\a,\b) circle[radius=2.6pt];
  \node[above=3pt] at (\a,\b) {\name};
}
\foreach \a/\b/\name in {34/2/B,34/0/A}{
  \draw[fill=white] (\a,\b) circle[radius=2.6pt];
  \node[right=3pt] at (\a,\b) {\name};
}
\node at (34,-3) {\textbf{c)}};
\end{tikzpicture}}
\caption{\textbf{a)} The graph of desire and reality of the permutation
$\pi=+5+4+1-7+3+6-2$. The 4-cycles are labelled A--D, and the corresponding
vertices of the simplified overlap graph carry the same labels.
\textbf{b)} The overlap graph of $\pi$. Each vertex is labelled by the two
vertices of the graph of desire and reality incident with the corresponding
desire edge; for example, the vertex labelled $(0,1)$ corresponds to the desire
edge joining $0$ and $1$. \textbf{c)} The simplified overlap graph of $\pi$.
\textbf{d)} The graph of desire and reality of the permutation $+5+4+1+2-6-3+7$,
obtained from $\pi$ by reversing the segment $-7+3+6-2$.}
\label{fig:overlap}
\end{figure}

An example of a graph of desire and reality is shown in Figure~\ref{fig:overlap}\,\textbf{a)}.
Since each vertex has degree 2, the graph of desire and reality decomposes uniquely
into alternating cycles. The length of a cycle is the number of its edges. A cycle
of length 2 indicates that desire meets reality, that is, the corresponding part of
the permutation is sorted. For example, there are two 2-cycles in the graph of
desire and reality of the permutation $+5+4+1+2-6-3+7$ in
Figure~\ref{fig:overlap}\,\textbf{d)}; they indicate that $+1$ is followed by $+2$
and that $+7$ is already at the end of the permutation. Since $+1+2\ldots+n$ is the
only signed permutation whose graph of desire and reality contains $n+1$ cycles,
sorting a permutation is equivalent to increasing the number of cycles to $n+1$.

The permutation in Figure~\ref{fig:overlap}\,\textbf{d)} is obtained from the
permutation in Figure~\ref{fig:overlap}\,\textbf{a)} by the reversal of the segment
$-7+3+6-2$. This reversal cuts the reality edge incident with $2$ and $14$ and the
reality edge incident with $3$ and $15$; that is, it acts on the extremities $2,3,14$
and $15$.

\begin{definition}
The \emph{overlap graph} of a signed permutation has the desire edges as vertices.
Two vertices are adjacent if the corresponding desire edges \emph{overlap}, that
is, the intervals spanned by them intersect but neither contains the other. A vertex
of the overlap graph is black if its desire edge spans an odd number of vertices
of the graph of desire and reality, and white otherwise. A permutation whose overlap
graph has no non-trivial all-white component is called \emph{hurdle-free}.
\end{definition}

An example of an overlap graph is shown in Figure~\ref{fig:overlap}\,\textbf{b)}.
The following theorem is classical.

\begin{theorem}[{\cite{ref16,ref3}}]\label{thm:distance}
Let $\pi$ be a hurdle-free signed permutation of length $n$, and let $c(\pi)$ be
the number of cycles in its graph of desire and reality. Then
$d_{\mathit{REV}}(\pi)=n+1-c(\pi)$. Furthermore, every signed permutation $\pi'$
of length $n$ that is not hurdle-free satisfies $d_{\mathit{REV}}(\pi')>n+1-c(\pi')$.
\end{theorem}

Since a reversal changes the number of cycles by at most one, every sorting
reversal of a hurdle-free permutation increases the number of cycles by one and
transforms it into another hurdle-free permutation. The graph of desire and reality
characterizes the permutations that can be sorted without reusing extremities,
which is the situation of the infinite site model.

\begin{theorem}\label{thm:extremities}
Let $\pi$ be a signed permutation that has a reversal sorting scenario in which no
two reversals act on a common extremity. Then all cycles of the graph of desire and
reality of $\pi$ have length 2 or 4, $\pi$ is hurdle-free, and the scenario is a
shortest one; its length is the number of 4-cycles.
\end{theorem}

\begin{proof}
A reversal that cuts the reality edges $(a,b)$ and $(c,d)$, where $a,b$ precede $c,d$ in the drawing, creates the reality edges $(a,c)$ and $(b,d)$; each new reality edge joins an extremity of one cut edge to an extremity of the
other. Consider a scenario $\rho_1,\ldots,\rho_t$ in which no two reversals act
on a common extremity. Then a reality edge created by some $\rho_i$ is never cut
later, and every reality edge of the graph of $\pi$ is cut at most once. The
scenario ends with the identity permutation, all of whose reality edges join
$2i$ and $2i+1$ for some $i$; hence every reality edge created during the scenario
joins a pair $2i,2i+1$, that is, it forms a 2-cycle together with the desire edge
of the same pair.

Let $C$ be a cycle of length at least 4. None of its reality edges joins a pair
$2i,2i+1$, so each of them is cut during the scenario. Let $\rho$ be the first
reversal cutting a reality edge $e=(u,w)$ of $C$, and let $e'$ be the other
reality edge cut by $\rho$. The vertex $u$ becomes joined to an extremity of
$e'$, and this extremity must be the desire partner $u'$ of $u$; similarly the
desire partner $w'$ of $w$ is an extremity of $e'$. Thus $e'=(u',w')$, and
$u'-u-w-w'-u'$, consisting of the desire edge $(u',u)$, the reality edge $e$,
the desire edge $(w,w')$ and the reality edge $e'$, is a cycle; hence $C$ has
length 4. The same argument shows that a reversal cutting a reality edge
$(2i,2i+1)$ of a 2-cycle would have to join $2i$ to its desire partner $2i+1$,
which is an extremity of the same cut edge, a contradiction. Therefore each
reversal acts on the two reality edges of one 4-cycle, and since every reality
edge of a 4-cycle is cut exactly once, the scenario has exactly $k$ reversals,
where $k$ is the number of 4-cycles.

The graph of desire and reality of $\pi$ has $n+1$ reality edges; $2k$ of them lie in 4-cycles, so $c(\pi)=(n+1-2k)+k=n+1-k$. By Theorem~\ref{thm:distance},
$d_{\mathit{REV}}(\pi)\ge n+1-c(\pi)=k$, with equality only if $\pi$ is hurdle-free.
Since the scenario has length $k$, equality holds, $\pi$ is hurdle-free and the
scenario is a shortest one.
\end{proof}

Cycles of length 4 therefore play a central role in the infinite site model.

\begin{definition}\label{def:twisted}
A \emph{rainbow cycle} is a cycle of length 4 whose two desire edges do not overlap.
A \emph{twisted cycle} is a cycle of length 4 whose two desire edges overlap.
\end{definition}

For example, in Figure~\ref{fig:overlap}\,\textbf{a)}, cycles A and B are rainbow
cycles and cycles C and D are twisted cycles. There are no other possibilities
for cycles of length 4. If a reversal acts on the two reality edges of a twisted
cycle, then it splits the cycle into two 2-cycles, increasing the number of cycles
by one; if it acts on the two reality edges of a rainbow cycle, the number of
cycles does not change.

From now on we consider hurdle-free signed permutations whose graph of desire and
reality contains only cycles of length 2 and 4, and call them \emph{permutations
from the infinite site model}. Cutting reality edges in two different cycles
joins the two cycles. Thus by Theorem~\ref{thm:distance} and the preceding
observation, for such a permutation $\pi$:
\begin{enumerate}
\item the reversal distance of $\pi$ is the number of 4-cycles in its graph of
desire and reality;
\item in each shortest reversal sorting scenario, each reversal transforms a twisted
cycle into two 2-cycles.
\end{enumerate}

\begin{definition}
 The vertices of the \emph{simplified overlap graph}
of a permutation $\pi$ from the infinite site model are the 4-cycles of the graph of desire and reality of $\pi$. Two vertices are
adjacent if a desire edge of one of the represented
4-cycles overlaps a desire edge of the other. A vertex is black if its 4-cycle
is twisted and white if its 4-cycle is a rainbow cycle.
\end{definition}

The simplified overlap graph contains all information
about the shortest reversal sorting scenarios of $\pi$. Indeed, every sorting reversal acts on the reality
edges of a twisted cycle, and the effect of such a reversal on the simplified
overlap graph is known (see e.g.~\cite{ref3}).

For the purpose of following a sequence of reversals we use the same
definition whenever all cycles have length 2 or 4. Splitting a twisted
cycle preserves this property, whether or not we know in advance that
the reversal is a sorting reversal.

\begin{theorem}[{\cite{ref16,ref3}}]\label{thm:overlap}
If a reversal acts on the reality edges of the twisted cycle represented by the
vertex $v$ of the simplified overlap graph, then the simplified overlap graph changes as follows:
\begin{enumerate}
\item all neighbours of $v$ change colour (white neighbours become black and black
neighbours become white),
\item every pair of neighbours of $v$ changes adjacency (if $u_1$ and $u_2$ are
both neighbours of $v$, then the edge $(u_1,u_2)$ is added if it was absent and
deleted if it was present),
\item the vertex $v$ is deleted.
\end{enumerate}
\end{theorem}

Since every sorting reversal transforms a permutation from the infinite site model
into another such permutation, the simplified overlap graph describes all shortest
reversal sorting scenarios. In the next subsection we describe how to work with
such black-and-white graphs.

\subsection{Black-and-white graphs, symmetric matrices over \texorpdfstring{$\F$}{F2} and the pressing game}

\begin{definition}
Let $G=(V,E)$ be a graph whose vertices are coloured black and white. Its
\emph{adjacency matrix} $A=A(G)$ is the $|V|\times |V|$ matrix over $\F$ with
$a_{i,j}=a_{j,i}=1$ if $(v_i,v_j)\in E$ and 0 otherwise for $i\ne j$, and
$a_{i,i}=1$ if $v_i$ is black and 0 if it is white. Thus $A$ is a symmetric
matrix over $\F$, and conversely every symmetric matrix over $\F$ is the adjacency
matrix of a black-and-white graph. The \emph{rank} of $G$ is the rank of $A(G)$
over $\F$.

\emph{Pressing} a black vertex $v$ has the following effect:
\begin{enumerate}
\item all neighbours of $v$ change colour,
\item every pair of neighbours of $v$ changes adjacency,
\item the vertex $v$ is deleted.
\end{enumerate}
We denote by $Gv$ the graph obtained from $G$ by pressing $v$.
\end{definition}

Pressing a black vertex is a step of Gaussian elimination on the adjacency
matrix. For $S\subseteq V$, we write $A[S]$ for the principal submatrix
of $A$ on $S$. If $A[S]$ is nonsingular, its Schur complement in $A$ is
\[
 A/A[S]=A[T]+A[T,S]A[S]^{-1}A[S,T],\qquad T=V\setminus S,
\]
where $A[T,S]$ has rows indexed by $T$ and columns indexed by $S$.

\begin{observation}[{\cite{ref17}}]\label{obs:gauss}
The matrix $A(Gv_i)$ is obtained from $A(G)$ by
adding row $i$ to every row $j$ with $a_{i,j}=1$ (all operations are in $\F$), including row $i$ last, and deleting the resulting all-zero row $i$ and all-zero column $i$. Equivalently, $A(Gv_i)$ is the Schur complement
$A/A[\{v_i\}]$. In particular, $\operatorname{rank} A(Gv_i)=\operatorname{rank} A(G)-1$.
\end{observation}

The \emph{pressing game} on a black-and-white graph is to find an order of
the vertices such that pressing them one after the other turns the graph
into the empty graph.

\begin{definition}
A sequence of distinct vertices $v_{i_1}v_{i_2}\ldots v_{i_k}$ is a
\emph{legitimate pressing sequence} if for each $j=1,\ldots,k$ the vertex
$v_{i_j}$ is black in $Gv_{i_1}v_{i_2}\ldots v_{i_{j-1}}$. It is a
\emph{successful pressing sequence} if it is legitimate and
$Gv_{i_1}\ldots v_{i_k}$ is an all-white graph without edges. We call $G$
\emph{pressable} if it has a successful pressing sequence that presses every
vertex, and we denote by $\SPS(G)$ the set of these sequences. Unless stated
otherwise, ``successful pressing sequence'' means a sequence in $\SPS(G)$.
\end{definition}

The following theorem was essentially proved by Bergeron~\cite{ref3}; we need it in this form, so we include a proof.

\begin{theorem}\label{thm:bergeron}
Let $G=(V,E)$ be a black-and-white graph in which each non-trivial component
contains at least one black vertex. For each black vertex $v$, let $B(v)$ be
the number of black neighbours of $v$, and let $W(v)$ be the number of white
neighbours. Let $v$ be a black vertex such that $W(v)-B(v)\ge W(u)-B(u)$
for every black neighbour $u$ of $v$. Then each non-trivial component of
$Gv$ contains at least one black vertex.
\end{theorem}

\begin{proof}
Assume, to the contrary, that $Gv$ has a non-trivial all-white component $H$.
Since $G$ has no such component, pressing $v$ created it, so $H$ contains vertices that are neighbours of $v$ in $G$ and are black in $G$. Let $u$ be one of them. Every white neighbour $w$ of $v$
in $G$ is a neighbour of $u$ in $G$: otherwise $w$ becomes black and
adjacent to $u$ in $Gv$, contradicting that $u$ lies in an all-white component
of $Gv$. Hence $W(v)\le W(u)$. Similarly, every black neighbour $w\ne v$ of $u$
in $G$ is a neighbour of $v$: otherwise $w$ remains black and adjacent
to $u$ in $Gv$. Hence $B(v)\ge B(u)$. Together with $W(v)-B(v)\ge W(u)-B(u)$
we get $W(v)=W(u)$ and $B(v)=B(u)$, and the above inclusions show that $u$ and
$v$ have the same neighbours apart from each other. But then $u$ is an isolated
white vertex in $Gv$, that is, a trivial component, a contradiction.
\end{proof}

\begin{theorem}[{\cite{ref17}}]\label{thm:pressable}
Let $G=(V,E)$ be a black-and-white graph in which each non-trivial component
contains at least one black vertex. Then
\begin{enumerate}
\item $G$ has a legitimate pressing sequence that leads to an all-white graph
without edges;
\item all such sequences have the same length, namely the rank of $A(G)$ over
$\F$, and lead to an all-white empty graph on
$|V|-\operatorname{rank} A(G)$ vertices;
\item every legitimate pressing sequence whose length is the rank of $A(G)$
leads to an all-white empty graph.
\end{enumerate}
\end{theorem}

In particular, $G$ is pressable if and only if $A(G)$ has full rank and every
component of $G$ contains a black vertex. The following characterization of legitimate
pressing sequences by principal minors is essentially due to Cooper and
Davis~\cite[Proposition~3]{ref8}; we include a short proof because it is used
throughout.

\begin{lemma}\label{lem:principal}
Let $A$ be the adjacency matrix of $G$, let $v_1,\ldots,v_k$ be distinct vertices
and $S_i=\{v_1,\ldots,v_i\}$. Then $v_1v_2\ldots v_k$ is a legitimate pressing
sequence if and only if $\det A[S_i]=1$ for $i=1,\ldots,k$. In this case
$A(Gv_1\ldots v_k)$ is the Schur complement $A/A[S_k]$; in particular, the
graph $Gv_1\ldots v_k$ depends only on the set $S_k$.
\end{lemma}

\begin{proof}
We use induction on $k$; the case $k=1$ is Observation~\ref{obs:gauss}. Assume that $v_1\ldots v_{k-1}$ is legitimate and
$B:=A(Gv_1\ldots v_{k-1})=A/A[S_{k-1}]$. The vertex $v_k$ can be pressed
if and only if $B_{v_k v_k}=1$. By the Schur determinant formula,
\[
 \det A[S_k]=\det A[S_{k-1}]\cdot B_{v_k v_k}=B_{v_k v_k}.
\]
By Observation~\ref{obs:gauss} and the quotient property of Schur
complements~\cite{ref12}, $A(Gv_1\ldots v_k)=B/B[\{v_k\}]=A/A[S_k]$.
\end{proof}

Consequently, whether a sequence $v_1\ldots v_k$ is legitimate depends only
on the induced subgraph $G[\{v_1,\ldots,v_k\}]$. For a set $S$ that is the
vertex set of a legitimate pressing sequence we write $GS$ for the graph
obtained by pressing the vertices of $S$ in any legitimate order. We write
$G[S]$ for the subgraph induced by $S$, and for a sequence $P$ we write
$G[P]$ for the subgraph induced by its vertex set. Note that
$(GS)[T]=(G[S\cup T])S$ for $T\subseteq V\setminus S$.

If a black-and-white graph is the simplified overlap graph of a permutation
from the infinite site model, then it has full rank. Indeed, if there are $k$ 4-cycles, then the permutation can be sorted by $k$ reversals, each decreasing the rank by 1, and we arrive at the $0\times 0$ matrix. Moreover, shortest scenarios
and successful pressing sequences correspond to each other.

\begin{theorem}\label{thm:bijection}
The adjacency matrix of the simplified overlap graph of a permutation $\pi$
from the infinite site model has full rank over $\F$. There is a bijection
between the shortest reversal sorting scenarios of $\pi$ and the successful
pressing sequences of its simplified overlap graph: the successful pressing
sequence $v_1v_2\ldots v_k$ corresponds to the scenario whose $j$th reversal
reverses the segment bounded by the two reality edges of the twisted cycle
represented by $v_j$.
\end{theorem}

\begin{proof}
By~\cite{ref16,ref3}, the reversal distance of a permutation from the infinite site model is the
number of 4-cycles in its graph of desire and reality, and every sorting reversal reverses the
segment bounded by the reality edges of a twisted cycle. By Theorem~\ref{thm:overlap}, the effect of such a
reversal on the simplified overlap graph is pressing the corresponding black vertex. Hence every
shortest reversal sorting scenario yields a successful pressing sequence. Since a shortest scenario
is determined by the order of its reversals, this map is injective. It also shows that the adjacency
matrix has full rank, since the length of a shortest scenario equals the number of 4-cycles, which
is the dimension of the matrix.

Conversely, every successful pressing sequence describes a sequence of reversals that eliminates
all 4-cycles, and the only permutation with only 2-cycles is the identity; hence it describes
a shortest scenario. This map is injective as well. Both sets are finite, so the maps are bijections.
\end{proof}

We verified Theorem~\ref{thm:bijection} by computer on 400 random permutations from the infinite site
model (Section~\ref{sec:check}). Our arguments below use only that the simplified overlap graph
is pressable. Therefore we work with arbitrary pressable graphs.

\subsection{The 4-reversal conjecture and the main theorem}\label{sec:main}

For two sequences $X$ and $Y$ of the same length, $\LCS(X,Y)$ denotes the length
of a longest common subsequence. We prove the following form of the
4-reversal conjecture~\cite{ref25,ref5}. The hypothesis that $G$ is pressable
means that we consider orderings of its whole vertex set.
We deduce the pressing game conjecture of Bixby, Flint and
Miklós~\cite[Conjecture~6]{ref5} for graphs of arbitrary rank in
Corollary~\ref{cor:arbitrary}.

\begin{theorem}[4-reversal conjecture]\label{thm:four}
Let $G$ be a pressable black-and-white graph on $n$ vertices. Let $\M_4(G)$
be the graph whose vertices are the successful pressing sequences of $G$,
two sequences $X$ and $Y$ being adjacent if $\LCS(X,Y)\ge n-4$.
Then $\M_4(G)$ is connected.
\end{theorem}

\begin{figure}[!htb]
\centering
\resizebox{.97\linewidth}{!}{%
\begin{tikzpicture}[x=14pt,y=14pt,font=\small,every node/.style={inner sep=1pt},line width=.62pt]
\foreach \i in {0,2,...,22} \draw (\i,0)--({\i+1},0);
\foreach \i/\j in {0/9,1/8,2/20,3/21,4/13,5/12,6/15,7/14,10/19,11/18,16/22,17/23}
   \draw (\i,0) arc[start angle=180,end angle=0,radius={(\j-\i)*7pt}];
\foreach \v [count=\i from 0] in {0,6,5,12,11,18,17,8,7,1,2,20,19,10,9,16,15,22,21,3,4,13,14,23}
   \node at (\i,-.48) {$\v$};
\foreach \v [count=\i from 1] in {-3,-6,-9,-4,+1,-10,-5,-8,-11,+2,+7}
   \node at ({2*\i-.5},-1.42) {$\v$};
\foreach \v/\i in {c/.5,a/2.5,e/4.5,f/6.5,d/10.5,b/16.5}
   \node at (\i,.49) {$\v$};
\node at (11.5,-3) {\textbf{I.}};
\begin{scope}[shift={(25,.65)}]
\draw (0,3.3)--(0,0)--(1.8,0)--(3.6,3.3)--(3.6,0)--(1.8,3.3)--(0,3.3);
\draw (1.8,3.3)--(3.6,3.3) (1.8,0)--(3.6,0);
\foreach \name/\y in {a/3.3,b/0}{
  \draw[fill=black] (0,\y) circle[radius=2.7pt];
  \node[left=4pt] at (0,\y) {$\name$};
}
\foreach \name/\x/\y/\side in {c/1.8/3.3/above,e/3.6/3.3/above,d/1.8/0/below,f/3.6/0/below}{
  \draw[fill=white] (\x,\y) circle[radius=2.7pt];
  \node[\side=4pt] at (\x,\y) {$\name$};
}
\end{scope}
\node at (26.8,-3) {\textbf{II.}};
\end{tikzpicture}}
\caption{\textbf{I.} The graph of desire and reality of the permutation
$\pi=-3-6-9-4+1-10-5-8-11+2+7$. The 4-cycles are labelled $a$--$f$
(each label is placed above one of the two reality edges of the cycle),
and the corresponding vertices of the simplified overlap graph carry the
same labels. \textbf{II.} The simplified overlap graph of $\pi$.}
\label{fig:sharp}
\end{figure}
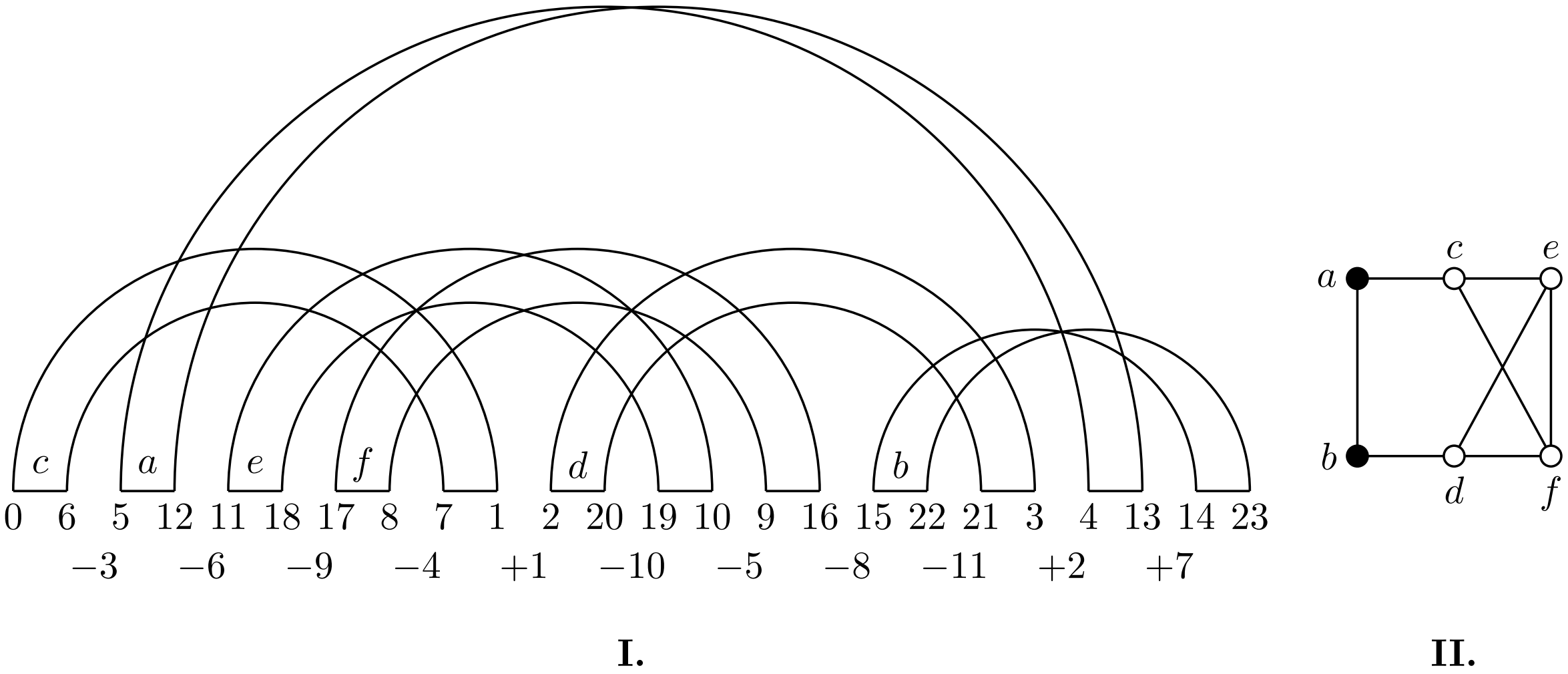

The following example shows that the conjecture would not hold, even for
simplified overlap graphs of permutations from the infinite site model, if
4 was replaced by 3. Consider the permutation
\[
             -3-6-9-4+1-10-5-8-11+2+7 .
\]
Its graph of desire and reality and its simplified overlap graph are shown in
Figure~\ref{fig:sharp}. The permutation has exactly four shortest reversal
sorting scenarios; as sequences of 4-cycles they are
\[
 P_1=ac\,ef\,bd,\qquad P_2=ac\,fe\,bd,\qquad
 P_3=bd\,ef\,ac,\qquad P_4=bd\,fe\,ac .
\]
Indeed, pressing $a$ forces $c$ next. The black vertices are then $b,e,f$.
Pressing $b$ would isolate the all-white edge $ef$. After pressing $e$ the
black vertices are $f,d$, and pressing $d$ would isolate the all-white
edge $bf$. Thus $f$ must follow $e$, and then $b,d$ in this order.
The other three sequences follow by symmetry.

We have $\LCS(P_1,P_2)=\LCS(P_3,P_4)=5$, while the longest common
subsequence of any other pair has length 2. Indeed, the three pairs
$\{a,c\}$, $\{e,f\}$ and $\{b,d\}$ occur in opposite orders in the two groups.
Therefore the meta-graph would be disconnected if 4 was replaced by 3.

We call a reordering of a sequence an elementary perturbation if it moves
at most two elements and at most one substring (consecutive part) to new
positions. Formally:

\begin{definition}\label{def:move}
Let $X$ and $Y$ be two orderings of a finite set $V$. Then $Y$ is obtained
from $X$ by an \emph{elementary perturbation} if there is a set $D\subseteq V$
with $|D|\le2$ such that the restriction of $Y$ to $V\setminus D$ is obtained
from the restriction of $X$ to $V\setminus D$ by moving one (possibly empty)
substring to another position. For a pressable graph $G$, the \emph{perturbation
graph} $\M(G)$ has $\SPS(G)$ as vertex set, two sequences being adjacent if
one is obtained from the other by an elementary perturbation.
\end{definition}

The relation is symmetric, and it coincides with the informal description:
if the restrictions to $V\setminus D$ differ by moving the substring $B$,
then we can move the shortest substring of $X$ containing $B$ (it consists
of $B$ and possibly some elements of $D$) to its new place, and then move
the at most two elements of $D$ to their final positions; conversely,
deleting the moved elements turns a substring move into a substring move.
If $\LCS(X,Y)\ge n-3$, then $Y$ is obtained from $X$ by an elementary
perturbation, since three single elements can be moved (the third one as
a substring of length one).

\begin{theorem}\label{thm:old}
For every pressable black-and-white graph $G$, the perturbation graph
$\M(G)$ is connected.
\end{theorem}

In the example above, $P_1=acefbd$ is transformed into $P_3=bdefac$ by moving
the vertices $a$ and $c$ and moving the substring $bd$. Thus the substring
has length two. We show that this bound on the length of the substring
suffices in general.

\begin{theorem}[Stronger 4-reversal theorem]\label{thm:small}
Let $G$ be a pressable black-and-white graph.
Let $\M_s(G)$ be the graph on $\SPS(G)$ in which $X$ and $Y$ are adjacent
if there is a set $D$ of at most two vertices such that the restriction of
$Y$ to $V\setminus D$ is obtained from the restriction of $X$ to $V\setminus D$
by moving a substring of length at most 2. Then $\M_s(G)$ is connected.
\end{theorem}

Every move of $\M_s(G)$ displaces at most four vertices, so it is a move of
$\M_4(G)$, and it is also a move of $\M(G)$. Hence Theorem~\ref{thm:small}
implies both Theorem~\ref{thm:four} and Theorem~\ref{thm:old}.
The moves of $\M(G)$ and of $\M_4(G)$ are not comparable: moving four
vertices to four unrelated places is a move of $\M_4(G)$ but in general
not of $\M(G)$, and moving a long substring is a move of $\M(G)$ but
in general not of $\M_4(G)$.

\paragraph{The perturbations used in the proof.}
Let $n$ be the number of reversals. A proposal is described by a set $D$
of at most two positions, a substring of the remaining sequence together
with its new position, and the new positions of the elements of $D$.
There are $\binom n2+n+1=O(n^2)$ ways to choose $D$, $O(n^2)$ substrings
with $O(n)$ new positions, and $O(n^2)$ ways to place the elements of $D$.
In total there are $O(n^7)$ proposal descriptions for $\M(G)$. For $\M_s(G)$
there are only $O(n)$ substrings of length at most two, so we get $O(n^6)$
proposal descriptions.
We will use only quadratically many of these perturbations. Having chosen
an interval of the sequence, we will have a bounded number of choices
regardless of the length of the interval.

We apply one of the following rules to the interval, keeping the rest of
the sequence fixed. We require that the resulting sequence be successful.
\begin{enumerate}[label=\textup{(\roman*)}]
\item Exchange the first and last vertices, or exchange the first two
and the last two vertices as two disjoint pairs, keeping the order within
each pair.
\item Move the first two vertices to the end, in either order, or do the inverse.
\item In either reading direction use the following perturbation, subject
to the condition below.
\begin{equation}\label{eq:move}
 u\,P\,Q\,v\,L\quad\longleftrightarrow\quad v\,P\,L\,Q\,u,
 \qquad |L|\in\{1,2\},\qquad |Q|\ge3 .
\end{equation}
Here $u$ and $v$ are single vertices and $P$ may be empty. Deleting $u,v$ leaves
$PQL$ and $PLQ$, so we only have to move $L$, however long $Q$ is.
\end{enumerate}

On the left of~\eqref{eq:move}, once we have chosen $|L|$, it remains to
decide where to divide $PQ$. We use changes of colour
to determine this division. On the left, $Q$ is the longest suffix of $PQ$
all of whose vertices change the colour of $v$ when pressed. On the right,
$Q$ is the longest suffix of $PLQ$ all of whose vertices change the colour
of $u$ when pressed. We require both conditions, so that the inverse
perturbation is determined in the same way. The first vertex of the
interval is pressed as usual and is excluded from both counts.

For clarity, if the sequence is $XIY$ and the interval is $I$, we play the
pressing game on $(GX)[I]$. To read from right to left we reverse $I$ and
play on the graph whose adjacency matrix is the inverse of $A((GX)[I])$.
By Lemmas~\ref{lem:principal} and~\ref{lem:inverse}(c) the inverse
exists and the reversed sequence is successful in this graph. We reverse
the result again before putting it back between $X$ and $Y$.

Write $\Rgraph(G)$ for the graph on $\SPS(G)$ given by (i)--(iii).
In (i) we can delete the two end vertices, or delete one of the two pairs
and move the other. In (ii) we delete the two moved vertices. In (iii)
we have just seen that it suffices to move $u,v$ and $L$. Thus $\Rgraph(G)$ is a spanning subgraph of
$\M_s(G)$, and it suffices to prove the following theorem.

\begin{theorem}[Main theorem]\label{thm:main}
For every pressable black-and-white graph $G$, the graph $\Rgraph(G)$ is
connected.
\end{theorem}

We write $X\sim Y$ if $X$ and $Y$ are in the same component of $\Rgraph(G)$.

\paragraph{The Metropolis--Hastings ratio.}
For a fixed interval there are two
choices in (i) and four in (ii). In (iii) we choose the reading direction,
the side of the arrow and $|L|$. On the left, $|L|$ locates $v$ and the
changes of colour determine $Q$. On the right, the changes of colour
determine $Q$ and then $|L|$ locates $L$. Thus we have $2+4+8=14$ choices
for each of the $\binom n2$ intervals of length at least two.

\begin{corollary}\label{cor:chain}
For a permutation from the infinite site model with reversal distance $n\ge2$,
there is an irreducible Markov chain on its most parsimonious reversal
sorting scenarios with $14\binom n2$ proposal descriptions. For the uniform
distribution the Metropolis--Hastings ratio is one on every proposed
transition between distinct successful sequences.
\end{corollary}
\begin{proof}
Choose a description uniformly. Stay at the current sequence if the
description is inapplicable, a condition fails or the resulting sequence is
unsuccessful. Let $t(X,Y)$ be the number of descriptions mapping $X$ to $Y$.
Pairing each valid description with its inverse on the same interval gives
$t(X,Y)=t(Y,X)$ even if several descriptions give the same transition.
Hence the Metropolis--Hastings ratio for the uniform target distribution is
$t(Y,X)/t(X,Y)=1$ whenever $X\ne Y$ and $t(X,Y)>0$. Irreducibility follows
from Theorems~\ref{thm:bijection} and~\ref{thm:main}.
\end{proof}

For $n=0,1$ there is only one sequence. We can make the chain lazy by
staying at the current sequence with probability $1/2$ before drawing a
proposal.

\section{Basic lemmas}\label{sec:basic}
\subsection{Permutation lemmas}

\begin{lemma}[First permutation lemma]\label{lem:firstpermutation}
Let $xy r_1r_2\ldots$ be a successful pressing sequence of a black-and-white
graph $G$. If $(x,y)\notin E(G)$, then $yx r_1r_2\ldots$ is also a successful
pressing sequence of $G$.
\end{lemma}
\begin{proof}
Since $x$ and $y$ are not adjacent, pressing $x$ does not change the colour of
$y$, so $y$ is black in $G$, and pressing $y$ does not change the colour of $x$.
Hence $yx$ is legitimate. By Lemma~\ref{lem:principal}, $Gxy=Gyx$, so
$yx r_1r_2\ldots$ is successful.
\end{proof}

\begin{lemma}[Second permutation lemma]\label{lem:permute}
Assume that $r_1\ldots r_i\,r_{i+1}\ldots$ is a successful pressing sequence of
$G$, and that for some permutation $\rho$ of $[i]$ the sequence
$r_{\rho(1)}\ldots r_{\rho(i)}$ is a legitimate pressing sequence of $G$.
Then $r_{\rho(1)}\ldots r_{\rho(i)}\,r_{i+1}\ldots$ is also a successful
pressing sequence.
\end{lemma}
\begin{proof}
Every prefix set of the new sequence is either a prefix set of
$r_{\rho(1)}\ldots r_{\rho(i)}$ or a prefix set of the original sequence.
Apply Lemma~\ref{lem:principal}.
\end{proof}

We will often use the following consequence: if $P$ is a prefix of a successful
pressing sequence $PQ$ and $P'$ is any successful pressing sequence of $G[P]$,
then $P'Q$ is successful; similarly, if $Q'$ is any successful pressing sequence
of $GP$, then $PQ'$ is successful (both by Lemma~\ref{lem:principal}, since
$\det A[S\cup T]=\det A[S]\cdot\det(A/A[S])[T]$ for disjoint $S,T$ with
$A[S]$ nonsingular).

In particular, if $PIQ$ is successful, we may replace $I$ by any successful
pressing sequence of $(GP)[I]$. A perturbation of $I$ by one of the rules
in Section~\ref{sec:main} is a perturbation of the same kind in $PIQ$.
Indeed, by the observation after Lemma~\ref{lem:principal}, every subinterval
of $I$ has the same graph in both applications. Thus the changes of colour
in (iii) are the same, also when we read from right to left.

\subsection{Rank-based lemmas}

We call a symmetric matrix over $\F$ with zero diagonal, equivalently
an all-white graph, \emph{alternating}. We use the following standard facts.

\begin{lemma}\label{lem:alternating}
Let $N$ be an alternating matrix over $\F$ indexed by a finite set $V$.
\begin{enumerate}[label=\textup{(\alph*)}]
\item $\det N$ is the parity of the number of perfect matchings of the graph of
$N$. In particular, $N$ is singular if $|V|$ is odd.
\item $u\T N u=0$ for every vector $u\in\F^V$.
\item If $N$ is nonsingular, then $N^{-1}$ is alternating.
\item If $T\subseteq V$ and $N[T]$ is nonsingular, then the Schur complement
$N/N[T]$ is alternating.
\end{enumerate}
\end{lemma}
\begin{proof}
(a) Over $\F$, $\det N=\sum_\pi\prod_{u\in V}N_{u\pi(u)}$, where the sum is
over all permutations $\pi$ of $V$. Since $N$ is symmetric, $\pi$ and $\pi^{-1}$
give the same product, so the products of the permutations with $\pi\ne\pi^{-1}$
cancel in pairs. Since the diagonal of $N$ is zero, the product of an involution
with a fixed point is 0, and the product of a fixed-point-free involution is 1
if and only if its transpositions form a perfect matching of the graph of $N$.

(b) $u\T N u=\sum_{u'}N_{u'u'}u_{u'}^2+
2\sum_{\{u',u''\}}N_{u'u''}u_{u'}u_{u''}=0$.

(c) $N^{-1}$ is symmetric, and by Cramer's rule its diagonal entry at $u$ is
$\det N[V\setminus\{u\}]/\det N$. The matrix $N[V\setminus\{u\}]$ is alternating
of odd size, because $|V|$ is even by (a); so this entry is 0 by (a).

(d) Let $U=V\setminus T$. The diagonal entry of
$N/N[T]=N[U]+N[U,T]\,N[T]^{-1}\,N[T,U]$ at $u\in U$ is $0+w\T N[T]^{-1}w$,
where $w$ is the column of $u$ in $N[T,U]$; it vanishes by (b) and (c).
\end{proof}

In particular, an all-white component of a graph of full rank has an even number
of vertices, and a graph of full rank has no isolated white vertex. We use the
following simple fact several times.

\begin{lemma}\label{lem:rank}
Let $N$ be a nonsingular alternating matrix and $u$ a vector that has a nonzero
coordinate in every component of the graph of $N$. Then the graph of $N+uu\T$
is pressable.
\end{lemma}
\begin{proof}
We have $\det(N+uu\T)=\det N(1+u\T N^{-1}u)=1$. The black vertices of $N+uu\T$
are the elements of the support of $u$, and the edges of $N+uu\T$ differ from
those of $N$ only between two elements of the support of $u$. Hence if a
component $D$ of $N+uu\T$ contained no element of the support of $u$, then the
edges between $D$ and its complement would be the same in $N$, so $D$ would
be a union of components of $N$, each of which meets the support of $u$, a
contradiction. Thus every component contains a black vertex, and
Theorem~\ref{thm:pressable} applies.
\end{proof}

The next lemma removes all-white components in one step; it is a new ingredient
compared with the approach of~\cite{ref5}.

\begin{lemma}[All-white reduction]\label{lem:white}
Let $H$ be a pressable graph and $x$ a black vertex of $H$. Let $W$ be the union
of the vertex sets of the all-white components of $Hx$, and let
$K=V(H)\setminus(W\cup\{x\})$. Then $H$ has a successful pressing sequence
of the form $w_1\ldots w_{|W|}\,x\,k_1\ldots k_{|K|}$ with
$\{w_1,\ldots,w_{|W|}\}=W$.
\end{lemma}
\begin{proof}
Let $A=A(H)$ and let $\omega$ and $\kappa$ be the vectors of the neighbours of
$x$ in $W$ and in $K$. Since $A(Hx)=A[V(H)\setminus\{x\}]+\binom{\omega}{\kappa}(\omega\T,\kappa\T)$
and $Hx$ has no edge between $W$ and $K$, in $H$ a vertex $w\in W$ is black
if and only if it is a neighbour of $x$, and $w\in W$ is adjacent to $k\in K$
if and only if both are neighbours of $x$. Let $N=A(Hx)[W]$; it is a union
of components of the full-rank graph $Hx$, hence a nonsingular alternating
matrix, and $A[W]=N+\omega\omega\T$.

Each component $W_i$ of $Hx[W]$ contains a neighbour of $x$: otherwise,
by the above, $W_i$ would be an all-white component of $H$, contradicting
that $H$ is pressable. By Lemma~\ref{lem:rank}, $H[W]$ is pressable.
Moreover, $\det A[W\cup\{x\}]=\det A[\{x\}]\cdot\det N=1$, and the graph
obtained from $H$ by pressing $W\cup\{x\}$ is $A(Hx)/N=A(Hx)[K]$, because
$Hx$ has no edges between $W$ and $K$. The graph $Hx[K]$ consists of the
components of $Hx$ that contain a black vertex, so it is pressable.
Concatenating a successful pressing sequence of $H[W]$, the vertex $x$ and
a successful pressing sequence of $Hx[K]$ gives the claimed sequence
(Lemma~\ref{lem:principal}).
\end{proof}

We will use the lemma also in the following form. If every successful pressing
sequence of $H$ starts with $y$ and $x\ne y$ is black, then $y$ lies in an
all-white component of $Hx$. Indeed, $y$ must be one of the vertices
pressed before $x$ in Lemma~\ref{lem:white}.

\subsection{Rank-one perturbations of nonsingular alternating matrices}

We will have to compare the successful pressing sequences of two rank-one
perturbations $N+aa\T$ and $N+bb\T$ of the same nonsingular alternating
matrix $N$. In this subsection we collect facts about such matrices.
Throughout, $N$ is a nonsingular alternating matrix over $\F$ indexed by a
finite set $F$, so that $|F|$ is even, and
\[
                           M:=N^{-1},
\]
which is again alternating by Lemma~\ref{lem:alternating}.
(The matrix $M$ is not to be confused with the perturbation graph $\M(G)$.)
For $v\in\F^F$ we write
\[
                   \widehat v:=Mv,\qquad K_v:=N+vv\T,
\]
and we regard $K_v$ as a black-and-white graph: $u\in F$ is black if and only
if $v_u=1$, and two vertices $u\ne u'$ are adjacent if and only if
$N_{uu'}+v_uv_{u'}=1$. We identify a subset of $F$ with its characteristic
vector over $\F$, write $e_u$ for the unit vector of $u$ and $\supp v$ for
the support of $v$, and say that $v$ \emph{meets} a set $C\subseteq F$ if
$v_C\ne0$, where $v_C$ is the restriction of $v$ to $C$. For $S,T\subseteq F$ we write
$N[S]$ for the principal submatrix on $S$ and $N[S,T]$ for the submatrix with
rows in $S$ and columns in $T$. The graph of a symmetric matrix has an edge
between two distinct indices if the corresponding entry is 1, and the
components of the matrix are the vertex sets of the connected components of
its graph. The determinant of an empty matrix is 1.

We first explain why, when we want to prescribe the last vertex of a
successful pressing sequence, it is useful to consider the inverse matrix.

\begin{lemma}\label{lem:inverse}
Let $B$ be a nonsingular symmetric matrix over $\F$ indexed by a finite set $V$.
\begin{enumerate}[label=\textup{(\alph*)}]
\item If $T\subseteq V$ and $B[T]$ is nonsingular, then
$B^{-1}[V\setminus T]=(B/B[T])^{-1}$.
\item For every $S\subseteq V$ we have $\det B^{-1}[S]=\det B[V\setminus S]$.
\item An ordering of $V$ is a successful pressing sequence of the graph of $B$
if and only if its reversal is a successful pressing sequence of the graph
of $B^{-1}$.
\item $B$ and $B^{-1}$ have the same components, and the same all-white components.
\item If $\diag B$ denotes the column vector of diagonal entries of $B$, then
$B\diag B^{-1}=\diag B$.
\end{enumerate}
\end{lemma}
\begin{proof}
(a) Write $B$ in block form with respect to $T$ and $V\setminus T$, and let
$C=B[V\setminus T,T]\,B[T]^{-1}$ and $S=B/B[T]$. Multiplying out, and using
$B[T,V\setminus T]=B[V\setminus T,T]\T$, one checks that
$B=L\,(B[T]\oplus S)\,L\T$ with
$L=\left(\begin{smallmatrix}I&0\\ C&I\end{smallmatrix}\right)$.
Hence $S$ is nonsingular and $B^{-1}=L^{-{\mathsf T}}(B[T]^{-1}\oplus S^{-1})L^{-1}$.
The last block row of $L^{-{\mathsf T}}$ is $(0\ I)$ and the last block column
of $L^{-1}$ is $(0\ I)\T$, so the block of $B^{-1}$ on $V\setminus T$ is $S^{-1}$.

(b) If $B[V\setminus S]$ is nonsingular, then by (a), applied with $T=V\setminus S$,
the matrix $B^{-1}[S]$ is the inverse of $B/B[V\setminus S]$, whose determinant is
$\det B/\det B[V\setminus S]=1$ by the Schur determinant formula; so
$\det B^{-1}[S]=1$. If $B^{-1}[S]$ is nonsingular, then by (a), applied to
$B^{-1}$ with $T=S$, the matrix $B[V\setminus S]=(B^{-1})^{-1}[V\setminus S]$
is nonsingular. Hence $B[V\setminus S]$ and $B^{-1}[S]$ are both nonsingular or
both singular, which proves (b) over $\F$.

(c) Let $v_1\ldots v_m$ be an ordering of $V$ and $S_i=\{v_1,\ldots,v_i\}$.
By Lemma~\ref{lem:principal} and Theorem~\ref{thm:pressable}, it is a successful
pressing sequence of $B$ if and only if $\det B[S_i]=1$ for $1\le i\le m$.
The prefix sets of the reversal are the sets $V\setminus S_{m-i}$, $1\le i\le m$,
and $\det B^{-1}[V\setminus S_{m-i}]=\det B[S_{m-i}]$ by (b).
As $\det B[S_0]=\det B[S_m]=1$, the two conditions coincide.

(d) If $B$ is block diagonal with respect to a partition of $V$, then so is
$B^{-1}$. Hence every component of $B^{-1}$ is contained in a component of
$B$, and by symmetry, as $B=(B^{-1})^{-1}$, the components coincide.
Apply Lemma~\ref{lem:alternating}(c) to each all-white component in either graph.

(e) Take the diagonal in $BB^{-1}B=B$ and use
$u\T B^{-1}u=u\T\diag B^{-1}$ for every column $u$.
\end{proof}

We use the following abbreviations for a matrix $B$ on $V$.
Write $B\del S=B[V\setminus S]$ for deletion, and $B/S=B/B[S]$ for the
Schur complement if $B[S]$ is nonsingular. We omit braces on singletons.
Thus $A\del x$ deletes $x$, whereas $A/x$ presses $x$ if $x$ is black.
We identify a graph with its adjacency matrix when there is no danger of
confusion.

Reversal gives an isomorphism between $\Rgraph(A)$ and $\Rgraph(A^{-1})$.
For (i) and (ii) this follows directly from the rules. For (iii), let
$S,I,T$ be the vertex sets before, in and after the interval, respectively.
The graph of the reversed interval has matrix
\[
                (A^{-1}/T)[I]=\big((A/S)[I]\big)^{-1}.
\]
Indeed, $A^{-1}\del S=(A/S)^{-1}$ by Lemma~\ref{lem:inverse}(a).
Applying the same assertion to $A^{-1}\del S$ and $T$ gives the displayed
identity. Thus the two reading directions in (iii) are interchanged.

\begin{lemma}\label{lem:perturb}
Let $N,M,v,\widehat v$ and $K_v$ be as above.
\begin{enumerate}[label=\textup{(\alph*)}]
\item $K_v^{-1}=M+\widehat v\widehat v\T$ and $v\T K_v^{-1}v=0$.
The successful pressing sequences of $M+\widehat v\widehat v\T$ are the
reversals of those of $K_v$. Consequently every successful pressing
sequence of $K_v$ starts with a vertex of $\supp v$ and ends with a
vertex of $\supp\widehat v$.
\item $K_v$ is pressable if and only if $v$ meets every component of $N$.
If $N=N_1\oplus N_2$ is block diagonal with blocks indexed by $F_1$ and
$F_2$, and $v=(v_1,v_2)$ accordingly, then pressing the vertices of $F_1$
in $K_v$, in any legitimate order, leaves the graph $N_2+v_2v_2\T$.
If moreover $v$ meets every component of $N$, then $K_v$ has a successful
pressing sequence whose first $|F_1|$ vertices are the vertices of $F_1$.
\end{enumerate}
\end{lemma}
\begin{proof}
(a) Since $N\widehat v=v$, $v\T M=\widehat v\T$ and
$v\T\widehat v=v\T Mv=0$ (Lemma~\ref{lem:alternating}(b)), we get
\[
 (N+vv\T)(M+\widehat v\widehat v\T)
    =I+v\widehat v\T+v\widehat v\T+(v\T\widehat v)v\widehat v\T=I.
\]
In particular $K_v^{-1}v=\widehat v$. The statement on reversals is
Lemma~\ref{lem:inverse}(c). The first vertex of a successful pressing
sequence is black, so we get the last assertion by considering the diagonals
of $K_v$ and $K_v^{-1}$.

(b) If $v$ meets every component of $N$, then $K_v$ is pressable by
Lemma~\ref{lem:rank}. Conversely, a component $C$ of $N$ with $v_C=0$
is an all-white component of $K_v$, and its vertices can never be pressed.
In the block diagonal case, $K_v[F_2,F_1]=v_2v_1\T$, so the Schur complement
$K_v/F_1$ equals
\[
             N_2+\big(1+v_1\T(N_1+v_1v_1\T)^{-1}v_1\big)v_2v_2\T
                  =N_2+v_2v_2\T
\]
by (a) applied to $N_1$. If $v$ meets every component of $N$, then $v_1$
meets every component of $N_1$ and $v_2$ every component of $N_2$, so
$N_1+v_1v_1\T=K_v[F_1]$ and $N_2+v_2v_2\T$ are pressable, and a successful
pressing sequence of the first followed by one of the second is a successful
pressing sequence of $K_v$ (Lemma~\ref{lem:principal}).
\end{proof}

\section{The inductive framework}\label{sec:induction}

\subsection{The first and last vertices}

We denote by $\First(G)$ the set of vertices that are the first vertex of
some successful pressing sequence; $x\in\First(G)$ if and only if $x$ is
black and $Gx$ is pressable. Similarly, $\Last(G)$ is the set of possible
last vertices. For a pressable graph $G$ with adjacency matrix $A$ we have
\[
 t\in\Last(G)\quad\Longleftrightarrow\quad A\del t\text{ is pressable}.
\]
Indeed, any successful pressing sequence of $A\del t$ can be followed by
$t$, since $\det A=1$. By Lemma~\ref{lem:inverse}(c),
$\Last(G)=\First(A^{-1})$.

\begin{observation}\label{obs:ends}
Let $G$ be pressable, $x\in\First(G)$, $t\in\Last(G)$ and $x\ne t$.
There is a successful pressing sequence starting with $x$ and ending
with $t$ if and only if $(Gx)[V\setminus\{x,t\}]$ has no all-white component.
\end{observation}
\begin{proof}
The graph in question has adjacency matrix $(A/x)\del t=(A\del t)/x$.
This matrix is nonsingular, since $A\del t$ is nonsingular and $x$ is
black. Thus the assertion follows from Theorem~\ref{thm:pressable}.
\end{proof}

\subsection{The linking lemma}

\begin{definition}\label{def:classes}
Let $G$ be a pressable graph on $n\ge2$ vertices. Two successful pressing
sequences $X$ and $Y$ \emph{share a proper prefix set} if
$\{X_1,\ldots,X_k\}=\{Y_1,\ldots,Y_k\}$ for some $1\le k\le n-1$.
The equivalence classes of the transitive closure of this relation are
called \emph{prefix classes}.
\end{definition}

All successful pressing sequences that start with the same vertex belong
to the same prefix class, and so do all sequences that end with the same
vertex.

\begin{lemma}[Linking lemma]\label{lem:link}
Let $n\ge2$ and assume that Theorem~\ref{thm:main} holds for all pressable
graphs with fewer than $n$ vertices. Let $G$ be a pressable graph on $n$
vertices. If two successful pressing sequences of $G$ share a proper prefix
set, then they are in the same component of $\Rgraph(G)$. Consequently,
every prefix class lies in one component of $\Rgraph(G)$.
\end{lemma}
\begin{proof}
Let $X=PQ$ and $Y=P'Q'$ with $|P|=|P'|=k$ and common prefix set $S$,
$1\le k\le n-1$. By Lemma~\ref{lem:principal}, $P,P'\in\SPS(G[S])$ and
$Q,Q'\in\SPS(GS)$, and both graphs have fewer than $n$ vertices.
By assumption there is a series $P=P_0,P_1,\ldots,P_s=P'$ of successful
pressing sequences of $G[S]$ in which consecutive sequences differ by a
perturbation of~(i)--(iii). Each $P_jQ$ is a successful pressing sequence
of $G$ (Lemma~\ref{lem:permute}), and $P_jQ$ and $P_{j+1}Q$ differ by the
same perturbation, by the observation after that lemma. Hence $X\sim P'Q$.
In the same way, using a series of successful pressing sequences of $GS$
from $Q$ to $Q'$, we get $P'Q\sim P'Q'=Y$.
\end{proof}

Suppose now that Theorem~\ref{thm:main} is false, and let $G$ be a
counterexample with as few vertices as possible. Write $A=A(G)$ and
$V=V(G)$. We have $n\ge3$, since for $n\le1$ there is only one ordering
and for $n=2$ we can exchange the two vertices by (i).
By Lemma~\ref{lem:link}, for $x\in\First(G)$ we may speak of the component
of $\Rgraph(G)$ of the sequences starting with $x$, and similarly for
$t\in\Last(G)$. If a vertex can occur both first and last, these two
components need not be the same.

\begin{lemma}\label{lem:distinct}
There are distinct vertices $x\in\First(G)$ and $t\in\Last(G)$ such that
the sequences starting with $x$ and those ending with $t$ are in different
components of $\Rgraph(G)$.
\end{lemma}
\begin{proof}
Otherwise the first vertex of any sequence in one component is the last
vertex of every sequence in any other component. Take two components. All sequences in one of them start with $i$ and end
with $j$, say, and all sequences in the other start with $j$ and end with
$i$. A third component would have to share a last vertex with the second
one, which is impossible by Lemma~\ref{lem:link}.

Suppose that some $r\notin\{i,j\}$ is black. Every successful pressing
sequence of $A\del j$ starts with $i$, since it can be followed by $j$.
By the observation after Lemma~\ref{lem:white}, $i$ lies in an all-white
component of $(A/r)\del j$. Similarly $j$ lies in an all-white component
of $(A/r)\del i$. Thus in $Gr$ both $i$ and $j$ lie in all-white
components. Indeed, a shortest path from $\{i,j\}$ to a black vertex would
avoid one of $i,j$. Lemma~\ref{lem:white}, applied to $G$ and $r$, now
gives a successful pressing sequence with both $i,j$ before $r$, a
contradiction.

Hence $\diag A=e_i+e_j$. Applying the same argument to $A^{-1}$ gives
$\diag A^{-1}=e_i+e_j$. By Lemma~\ref{lem:inverse}(e),
$A(e_i+e_j)=e_i+e_j$. Thus $i,j$ are nonadjacent and have the same
neighbours. Interchanging them is an automorphism of $G$, so exchanging
the first and last vertices of a successful pressing sequence joins the
two components by (i).
\end{proof}

\subsection{The all-white components between two prescribed vertices}\label{sec:obstruction}

We first consider any pressable graph $G$ and any two distinct vertices
$x\in\First(G)$ and $t\in\Last(G)$. We will use the same argument in
Section~\ref{sec:classes}. Let $F=F(x,t)$ be the union of the vertex sets of
the all-white components of $Gx$ after deleting $t$, and put
$U=V\setminus(F\cup\{x,t\})$. In the order $F,U,t$ we have
\begin{equation}\label{eq:core}
 B:=A(Gx)=
 \begin{pmatrix}
 N&0&b\\
 0&H&d\\
 b\T&d\T&\beta
 \end{pmatrix},
 \qquad
 A[V\setminus\{x\},x]=
 \begin{pmatrix}a\\c\\\alpha\end{pmatrix}.
\end{equation}
In particular $a$ is the vector of the neighbours of $x$ in $F$ in $G$,
and $b$ is the vector of the neighbours of $t$ in $F$ in $Gx$.
As $B\del t$ is nonsingular, $N$ is nonsingular alternating and $H$ is
pressable. We allow $U$ to be empty. Every component of $N$ meets $a$
and $b$, since otherwise it would be an all-white component of $A\del t$
or of $B$, respectively.

Recall that $K_a=N+aa\T$ and $K_b=N+bb\T$. These are the two graphs
on $F$ that we obtain by pressing $F$ first or last, respectively.

\begin{lemma}\label{lem:orders}
For any $\sigma\in\SPS(K_a)$, $\tau\in\SPS(K_b)$ and $\rho\in\SPS(H)$,
both
\begin{equation}\label{eq:basic}
                  \sigma x\rho t\qquad\text{and}\qquad x\rho t\tau
\end{equation}
are successful pressing sequences of $G$. All three sets of choices are
nonempty.
\end{lemma}
\begin{proof}
Apply the all-white reduction to $A\del t$ and $x$, with $W=F$ and
$K=U$ in Lemma~\ref{lem:white}. We have $A[F]=K_a$, and the proof of that
lemma gives $\sigma x\rho$ for any such $\sigma,\rho$. We may append $t$.

For the second sequence press $x$ and then $\rho$. The vertex $t$ is now
black, since eliminating $N$ as well would add $b\T N^{-1}b=0$ to its
diagonal entry and would leave a nonsingular matrix of order one.
In other words,
\begin{equation}\label{eq:beta}
                     \beta+d\T H^{-1}d=1 .
\end{equation}
The column of $t$ on $F$ is still $b$, so pressing $t$ leaves $K_b$.
Both $K_a$ and $K_b$ are pressable by Lemma~\ref{lem:rank}.
\end{proof}

Let $X=r_1\ldots r_i\,x\ldots$ be a successful pressing sequence of $G$.
A vertex $v$ preceding $x$ is \emph{$f$-type} if it is a neighbour of $x$
when $v$ is pressed, and \emph{$r$-type} otherwise. Pressing an $f$-type
vertex changes the colour of $x$, and pressing an $r$-type vertex does
not change the colour nor the neighbourhood of $x$.
Every vertex of $\sigma$ in~\eqref{eq:basic} is of $f$-type. Indeed, the
column of $x$ on $F$ is $a$, which is also the diagonal of $K_a$. Whenever
a black vertex of $F$ is pressed, its neighbours in $F$ change both colour
and adjacency to $x$, so the equality is preserved. We will use this
observation again in Section~\ref{sec:finish}.

\paragraph{Reversing the sequences.}
Put $M=N^{-1}$, $\widehat a=Ma$ and $\widehat b=Mb$ as in Section~3.3.
Reversing the sequences interchanges $x,t$ and replaces $A$ by $A^{-1}$.
By Lemma~\ref{lem:inverse}(a),
\[
            (A^{-1}/t)\del x=\big((A/x)\del t\big)^{-1}.
\]
Thus $F$ and $U$ are unchanged by Lemma~\ref{lem:inverse}(d).
The triple $(N,a,b)$ is replaced by
\begin{equation}\label{eq:dual}
                         (M,\widehat b,\widehat a).
\end{equation}
Indeed, $A^{-1}\del x=B^{-1}$, and the column of $t$ in $B^{-1}$ is
$(\widehat b\T,(H^{-1}d)\T,1)\T$, as is seen by multiplication
in~\eqref{eq:core} using~\eqref{eq:beta}. This gives $a'=\widehat b$
in the reversed problem. Reversing again gives $a=Nb'$ and hence
$b'=\widehat a$.

\subsection{Minimality}

Return to our smallest counterexample. Among the pairs $(x,t)$ given by
Lemma~\ref{lem:distinct} choose one for which $|F(x,t)|$ is as small as
possible. By Observation~\ref{obs:ends}, $F$ is nonempty. If $|F|=2$,
then~\eqref{eq:basic} gives a perturbation of type (ii) between the two
components. Since $N$ is nonsingular alternating, we have $|F|\ge4$.
By reversal, $(t,x)$ is a minimizing pair for $A^{-1}$.

\begin{lemma}[Minimality lemma]\label{lem:min}
Every successful pressing sequence ending in $F$ is in the component of the
sequences starting with $x$, and every successful pressing sequence starting
in $F$ is in the component of the sequences ending with $t$. In particular,
no successful pressing sequence has both its first and its last vertex in $F$.
\end{lemma}
\begin{proof}
Let $r\in F\cap\Last(G)$. After pressing $x$ and deleting $r$, the graph
on $U\cup\{t\}$ is still pressable, with successful pressing sequence
$\rho t$ by~\eqref{eq:basic}. No all-white component can meet this set.
Consequently
\[
                          F(x,r)\subseteq F(x,t)\setminus\{r\}.
\]
By the choice of $(x,t)$ the sequences ending with $r$ and those starting
with $x$ are in the same component. Apply this argument to the reversed
sequences for the second assertion. The two components are different,
which gives the last assertion.
\end{proof}

\section{The four types}\label{sec:types}

We keep the notation of Section~\ref{sec:induction}. In the two sequences
in~\eqref{eq:basic}, all vertices of $F$ are pressed before $x$ or all
are pressed after $t$. By Lemma~\ref{lem:min} we cannot divide $F$ into
two nonempty sets $S,E$ and press them in the order
\[
                      S,\quad x,\quad \rho,\quad t,\quad E.
\]
The advantage of prescribing the two ends is that we can test $S$ in
$A$ and $E$ in $A^{-1}$ separately.

\begin{lemma}\label{lem:split}
Suppose that $\varnothing\ne S\subsetneq F$, $E=F\setminus S$ and
$N[S]$ is nonsingular. Then either $a_S$ misses a component of $N[S]$
or $\widehat b_E$ misses a component of $M[E]$.
\end{lemma}
\begin{proof}
By Lemma~\ref{lem:inverse}(b), $\det M[E]=\det N[S]=1$. Suppose that
both vectors meet every component of their respective matrices.
By~\eqref{eq:dual} and Lemma~\ref{lem:rank} we can press both
\[
          A[S]=N[S]+a_Sa_S\T \quad\text{and}\quad
          A^{-1}[E]=M[E]+\widehat b_E\widehat b_E\T .
\]

Press $S$ in a successful order of $A[S]$. We can press $x$ next, since
$\det A[S\cup\{x\}]=\det N[S]=1$. To see what remains, eliminate $x$
first in the calculation of the Schur complement. Eliminating $S$ in
$B$ does not affect the subgraph on $U\cup\{t\}$. Indeed, by~\eqref{eq:core}
only the diagonal entry at $t$ could change, and the change is
$b_S\T N[S]^{-1}b_S=0$. Thus we can press $\rho t$ as in~\eqref{eq:basic}.
The remaining matrix on $E$ is $(A^{-1}[E])^{-1}$ by
Lemma~\ref{lem:inverse}(a), so we can finish by reversing a successful
pressing sequence of $A^{-1}[E]$. This contradicts Lemma~\ref{lem:min}.
\end{proof}

We now start with an edge $zw$ of $N$ for which $a_z=1$. We would like
to apply Lemma~\ref{lem:split} with $S=\{z,w\}$. The difficulty is that
$\widehat b$ may meet only some of the components left in $M$.
It suffices to leave just one such component for the end.

\begin{lemma}\label{lem:leaf}
If $z\in\supp a$ and $N_{zw}=1$, then
\begin{equation}\label{eq:leaf}
                      \supp\widehat b\subseteq\{z,w\}.
\end{equation}
The same assertion holds with $(N,a)$ and $(M,\widehat b)$ interchanged.
\end{lemma}
\begin{proof}
Put $R=F\setminus\{z,w\}$. The matrix $M[R]$ is nonsingular by
Lemma~\ref{lem:inverse}(b), since $\det N[\{z,w\}]=1$. Suppose that
some component $E$ of $M[R]$ meets $\widehat b$, and put $S=F\setminus E$.
Then $M[E]$ and $N[S]$ are nonsingular. By Lemma~\ref{lem:split}, some
component $C$ of $N[S]$ misses $a$. Since $z$ and $w$ are adjacent and
$a_z=1$, we have $C\subseteq R\setminus E$.

By Lemma~\ref{lem:inverse}(a),(d), $C$ is also a component of
$N[S]^{-1}=M/E$. But $M[C,E]=0$, so eliminating $E$ changes no row of
$C$ on $S$. Hence $C$ is a component of $M$, and therefore of $N$,
contrary to the fact that $a$ meets every component of $N$.
The second assertion follows by reversal, using~\eqref{eq:dual}.
\end{proof}

Thus one edge incident with $\supp a$ already determines where
$\widehat b$ can be nonzero. We use the following terminology.
A vertex $z$ is a leaf of $N$ attached to $w$ if $w$ is the only neighbour
of $z$ in the graph of $N$, that is, if $Ne_z=e_w$; equivalently $Me_w=e_z$,
that is, $w$ is a leaf of $M$ attached to $z$.

\begin{lemma}[The four types]\label{lem:types}
The graph of $N$ is connected and $(N,a,b)$ has one of the following four
types.
\[
\begin{array}{c@{\qquad}c@{\qquad}c@{\qquad}l}
\toprule
 \text{Type}&a&\widehat b&\text{Condition}\\
\midrule
 \mathrm{I}   &e_w     &e_w      &\\
 \mathrm{II}  &e_w+e_z &e_w      &Ne_z=e_w\\
 \mathrm{III} &e_z     &e_w      &Ne_z=e_w\\
 \mathrm{IV}  &e_w     &e_w+e_z  &Ne_w=e_z\\
\bottomrule
\end{array}
\]
Types II and IV are interchanged by reversal.
\end{lemma}
\begin{proof}
Suppose first that $z\in\supp a\setminus\supp\widehat b$.
The vertex $z$ has a neighbour $w$, since $N$ is nonsingular.
By~\eqref{eq:leaf} and $\widehat b\ne0$ we have $\widehat b=e_w$, and
$w$ is the only neighbour of $z$. Thus $Me_w=e_z$. Applying
Lemma~\ref{lem:leaf} to $w$ in $M$ gives $\supp a\subseteq\{z,w\}$.
These are types II and III. If the opposite set difference is nonempty,
the same argument after reversal gives type IV or III.

If the two supports coincide, then by~\eqref{eq:leaf} their common size is
at most two. Size two would force the two vertices to form a component of
$N$ and $a$ to miss every other component, impossible since $|F|\ge4$.
This leaves type I. Finally, $a$ and $\widehat b$ meet every component
of $N$, since $a,b$ do and $M$ is invertible on each component.
In each type one of $a,\widehat b$ is a unit vector, so $N$ is connected.
\end{proof}

\section{Proof of Theorem~\ref{thm:main}}\label{sec:finish}

Recall that we want to connect $\sigma x\rho t$ to $x\rho t\tau$.
By Lemma~\ref{lem:link} we may replace the first sequence by any successful
pressing sequence ending with $t$, and the second by any successful pressing
sequence starting with $x$. We will choose the two sequences so that they
differ by a single perturbation.

\subsection{Types II, III and IV}

Types II and IV are interchanged by reversal, so we may assume that
$Ne_z=e_w$, $\widehat b=e_w$ and $a\in\{e_z,e_z+e_w\}$. We will exchange
the pair $zw$ and the pair $xt$. The point is that after pressing either
pair we obtain the same graph on the vertices between the two pairs.
Put
\[
               J=F\setminus\{z,w\},\qquad N_0=N[J],\qquad h=N[J,w].
\]
Expanding the determinant of $N$ along the row and then the column of the
leaf $z$ gives $\det N_0=1$. Since $N$ is connected, $h$ meets every
component of $N_0$. Choose $qR\in\SPS(N_0+hh\T)$ by Lemma~\ref{lem:rank}.
The first vertex $q$ exists since $|J|\ge2$.

We have $zwqR\in\SPS(K_a)$. Indeed, pressing $z$ leaves $w$ black with
column $h$ on $J$, and the block on $J$ is $N_0$. Moreover, every
successful pressing sequence of $K_b$ ends with $w$, since $\widehat b=e_w$
(Lemma~\ref{lem:perturb}(a)).
By~\eqref{eq:basic} we can therefore start with $z$ and we can end with
$w$. By Lemma~\ref{lem:min} we cannot do both in the same sequence.

We use this last fact to determine how $U$ is joined to $x$ and $t$.
By Observation~\ref{obs:ends}, $(A/z)\del w$ has an all-white component.
In the order $x,J,U,t$ this matrix is
\begin{equation}\label{eq:zw}
 \begin{pmatrix}
 0&0&0&1\\
 0&N_0&0&h\\
 0&0&H&d+c\\
 1&h\T&(d+c)\T&\beta+1
 \end{pmatrix}.
\end{equation}
Indeed, on these sets the columns of $x$ and $z$ in $A$ are
$(1,0,c\T,\alpha)\T$ and $(1,0,c\T,1+\alpha)\T$, respectively,
since $a_z=b_z=1$ and $z$ has no neighbour in $J$ in $N$.
Comparing the two outer products gives~\eqref{eq:zw} from~\eqref{eq:core}.

The component of $t$ contains $x$ and all of $J$, since $h$ meets
every component of $N_0$. Every component meeting $U$ contains a black
vertex, since $H$ is pressable. Thus the component of $t$ is all-white
and has no vertex in $U$. By~\eqref{eq:zw} and~\eqref{eq:beta},
\begin{equation}\label{eq:cd}
                   \beta=1,\qquad d=c,\qquad c\T H^{-1}c=0 .
\end{equation}

We claim that both sequences in the following exchange are successful.
\begin{equation}\label{eq:pairs}
              zw\,q\,\rho\,R\,xt
               \quad\longleftrightarrow\quad
              xt\,q\,\rho\,R\,zw .
\end{equation}
The reason for inserting $\rho$ just after $q$ is that the first press
in $qR$ restores $H$ on $U$. Indeed, after either $zw$ or $xt$ the matrix
on $J,U$ is
\[
 \begin{pmatrix}
 N_0+hh\T & hc\T\\
 ch\T & H+cc\T
 \end{pmatrix}.
\]
For $zw$, pressing $z$ leaves $w$ black with columns $h,c$ on $J,U$
and leaves the block $N_0\oplus H$ on $J,U$. For $xt$, use~\eqref{eq:core}
and~\eqref{eq:cd}. Since $h_q=1$, pressing $q$ adds $cc\T$ to the
block on $U$, so we can press $\rho$. The block between the remaining
vertices of $J$ and $U$ after pressing $q$ has the form $kc\T$ for some
column $k$. Thus pressing $\rho$ changes the remaining block on $J$ by
$k(c\T H^{-1}c)k\T=0$, so $R$ is legitimate.

For the last two presses we need only check the determinant on the
penultimate prefix set. On the left it is $\det(A\del t)=1$, and on
the right it is $\det(A\del w)=1$, since both $t$ and $w$ are in
$\Last(G)$. Thus~\eqref{eq:pairs} joins the two components by (i).

\subsection{Type I}

Now $a=\widehat b=e_w$ and $b=Ne_w$. Put $J=F\setminus\{w\}$ and
$h=N[J,w]$. In $K_a$ only $w$ is black and
\[
                      K_a/w=K_b[J]=N[J]+hh\T .
\]
Thus we may take $\sigma=wQ$ and $\tau=Qw$ in~\eqref{eq:basic}, with
the same ordering $Q$ of $J$. Indeed, choose $wQ\in\SPS(K_a)$. Then
$Q$ is legitimate in $K_b$, and the last press is legitimate since $K_b$
is nonsingular. The two sequences we want to connect are
\begin{equation}\label{eq:I}
                      wQx\rho t,\qquad x\rho t Qw .
\end{equation}

If $\rho$ is empty, the two sequences already have the form~\eqref{eq:move}
with $L=t$. In general we would like to move all but at most one vertex
of $\rho$ to the position immediately after $w$ in the first sequence.
We first give a sufficient condition for doing this.

\paragraph{The case $c=\diag H$.}
Write $\rho=PR$, where $|P|$ is even and $|R|\le1$. We claim that
\begin{equation}\label{eq:slide}
                w\,P\,Q\,x\,Rt
                 \quad\longleftrightarrow\quad
                x\,P\,Rt\,Q\,w
\end{equation}
is a perturbation of type (iii). The right side is the second sequence
of~\eqref{eq:I}. After pressing $w$ on the left, the matrix on $U$ is
$H$, the vertex $x$ has no neighbours in $U$, and the block between
$J$ and $U$ is $hc\T$. Since $c=\diag H$, every black vertex of $U$
has column $h$ on $J$ and every white vertex has column zero.
This property is preserved when a black vertex of $U$ is pressed, since
exactly its neighbours in $U$ change colour and have $h$ added to their
columns on $J$.

It follows that $P$ is legitimate and each press in $P$ adds $hh\T$
to the block on $J$ without affecting $x$. Since $|P|$ is even, the
block on $J\cup\{x\}$ is unchanged. Hence $Qx$ is legitimate. The two
prefixes $wPQx$ and $wQxP$ have the same vertex set, so the suffix $Rt$
is legitimate by Lemma~\ref{lem:permute}.

It remains to check that the two colour tests in (iii) give precisely $Q$.
On the left, all vertices of $P$ are of $r$-type with respect to $x$,
and all vertices of $Q$ are of $f$-type, by the observation following
Lemma~\ref{lem:orders}. On the right, after pressing $x$ the vertex $w$
has no neighbours in $U\cup\{t\}$, since $b_w=0$. Just before $Q$ the
column of $w$ on $J$ is $h$, the diagonal of $K_b[J]$. Thus every press
in $Q$ changes the colour of $w$ by the same observation. This proves
both conditions, also when $P$ is empty. Since $|Q|=|F|-1\ge3$ and
$L=Rt$ has length one or two,~\eqref{eq:slide} joins the two components.

\paragraph{Exchanging the endpoints.}
There is another simple way of joining the two components if $t$ is black
in $G$. In this case we can exchange $w$ and $t$ in the first sequence
of~\eqref{eq:I}, obtaining
\begin{equation}\label{eq:swap}
                       wQx\rho t
                \quad\longleftrightarrow\quad tQx\rho w .
\end{equation}
Indeed, $tQ$ is legitimate since $t$ is black and has column $h$ on $J$,
just like $w$. To check the prefix through $x$, eliminate $x$ first.
In $B$ the block on $\{t\}\cup J$ is $N$ with $t$ in place of $w$ and
with $\beta$ added at the diagonal entry of $t$. Its determinant is still
1, since the cofactor at $t$ is $\det N[J]=0$ by Lemma~\ref{lem:alternating}(a).
For the same reason the $t,t$ entry of its inverse is zero. As the only
edges to $U$ go through $t$, eliminating this block leaves $H$ unchanged.
Thus $x\rho$ can follow $tQ$, and the last press is legitimate since
$\det A=1$. The new sequence ends with $w$, as does the second sequence
of~\eqref{eq:I}, so we are done by Lemma~\ref{lem:link} and (i).

\subsection{The remaining case of type I}

We may also use either of the preceding perturbations on the reversed
sequences. Put
\[
            D=H^{-1},\qquad g=Dd,\qquad p=\diag H,\qquad q=\diag D.
\]
We use primes for the entries in~\eqref{eq:core} after reversal.
As we saw in deriving~\eqref{eq:dual}, $H'=D$ and $c'=g$.
Thus if $g=q$ we are done by~\eqref{eq:slide}. It remains to show that
if $c\ne p$ and $g\ne q$, then either $t$ is black in $G$ or $x$ is
black in the graph of $A^{-1}$.

We first show that $x$ is the only possible first vertex if we restrict
$G$ to $\{x\}\cup U$. Indeed, any other first vertex would allow us to
connect the two sequences in~\eqref{eq:basic} by the linking lemma.
For convenience write
\[
              C(H,c)=\begin{pmatrix}1&c\T\\ c&H+cc\T\end{pmatrix}.
\]
This is $A[\{x\}\cup U]$, and similarly $C(D,g)=A^{-1}[\{t\}\cup U]$.

\begin{lemma}\label{lem:forced}
Every successful pressing sequence of $C(H,c)$ starts with $x$ and
every successful pressing sequence of $C(D,g)$ starts with $t$.
\end{lemma}
\begin{proof}
Suppose that besides $x\rho$ there is a successful pressing sequence
$PxR$ of $C(H,c)$ with $P$ nonempty. By Lemma~\ref{lem:permute} applied
to $x\rho t\tau$, the sequence $PxRt\tau$ is successful in $G$. We claim
that $P\sigma xRt$ is also successful.

Let $S$ be the vertex set of $P$. Since $x$ is black both before and
after $P$, we have $c_S\T A[S]^{-1}c_S=0$. The block from $F\cup\{x\}$
to $S$ is $\binom{a}{1}c_S\T$. Thus pressing $P$ leaves the block on
$F\cup\{x\}$ unchanged, so $\sigma x$ is legitimate. To check the suffix
$Rt$, eliminate $x$ first in the calculation of the Schur complement.
In~\eqref{eq:core}, eliminating $F$ leaves the block on $U\cup\{t\}$
unchanged, since $b\T N^{-1}b=0$. Hence $Rt$ is legitimate just as
after $Px$ in $PxRt\tau$.

The two new sequences start with the same vertex. One ends with $t$
and the other has the same last vertex as $x\rho t\tau$, since $F$ is
nonempty. This contradicts Lemma~\ref{lem:link} and the choice of $x,t$.
Reversing the sequences gives the assertion for $C(D,g)$.
\end{proof}

\begin{lemma}\label{lem:parity}
If $c\ne p$ and $g\ne q$, then
\[
                      c\T q=g\T p=1,\qquad c\T g=0 .
\]
\end{lemma}

\begin{proof}[Completion of the proof of Theorem~\ref{thm:main}]
By~\eqref{eq:beta} and Lemma~\ref{lem:parity},
\[
            \beta=1+d\T Dd=1+g\T H g=1+g\T p=0 .
\]
Similarly $\beta'=1+c\T q=0$, since $d'=Dc$ by reversing twice.
Taking the $x,t$ entry of $AA^{-1}=I$ gives
\[
                  \alpha'=\alpha+a\T\widehat b+c\T g=\alpha+1 ,
\]
where we used $a=\widehat b=e_w$. Thus $A_{tt}=\beta+\alpha$ and $(A^{-1})_{xx}=\beta'+\alpha'$ sum to $1$.
We can apply the exchange~\eqref{eq:swap} in one of the two directions,
as desired.
\end{proof}

\begin{proof}[Proof of Lemma~\ref{lem:parity}]
Put $Y=c+p$ and $Z=g+q$. Identifying vectors with their supports, these
are the nonempty sets of black vertices in $U$ in $C(H,c)$ and $C(D,g)$,
respectively. Write $C=C(H,c)$. By multiplication, using $Dp=q$ from
Lemma~\ref{lem:inverse}(e),
\[
 C^{-1}=\begin{pmatrix}1+c\T q&f\T\\ f&D\end{pmatrix},
 \qquad f=Dc=q+DY .
\]

Let $u\in Y$. By Lemma~\ref{lem:forced} and the observation following
Lemma~\ref{lem:white}, $x$ belongs to an all-white component of $C/u$.
The same vertex set is an all-white component of
$(C/u)^{-1}=C^{-1}\del u$ by Lemma~\ref{lem:inverse}(a),(d).
Since $x$ is white in both graphs, $c_u=1$ and $c\T q=1$, so $p_u=0$.
In $C/u$ the neighbours of $x$ are precisely the vertices of
$\supp He_u$, and the colour vector on $U\setminus\{u\}$ is the
restriction of $p+He_u$. These neighbours are white both here and
in $C^{-1}\del u$. Thus, interchanging $(H,c)$ and $(D,g)$ for the
second assertion, we have
\begin{align*}
 c\T q=1,&\qquad \supp He_u\subseteq p\setminus q &&(u\in Y),\\
 g\T p=1,&\qquad \supp De_z\subseteq q\setminus p &&(z\in Z).
\end{align*}
In particular $Y\cap Z=\varnothing$, since $(He_u)\T De_u=1$ for every $u$.

It remains to show that $p\T q=0$, since then
$0=Y\T Z=(c+p)\T(g+q)=c\T g$. Suppose to the contrary that $p\T q=1$.
Take a shortest path in $C^{-1}$ from $x$ to a black vertex. Such a path
exists since $C^{-1}$ is pressable. Every $u\in Y$ lies on this path,
since deleting $u$ leaves $x$ in an all-white component. Only the last
vertex of the path is black. Thus at most one vertex of $Y$ belongs to
$q$, and since $Y\T q=c\T q+p\T q=0$, none does.

Let $y$ be the last vertex of $Y$ on the path. In $C^{-1}\del y$ all
vertices of $Y\setminus\{y\}$ are still in the all-white component of
$x$. Hence for each $v\in q$ we have $f_v=0$ and
$D[v,Y\setminus\{y\}]=0$. From $f=q+DY$ we get
\[
                         D_{vy}=1\qquad(v\in q).
\]
Now choose $z\in Z$. In $C(D,g)/z$ the neighbours of $t$ form the
nonempty set $\supp De_z\subseteq q\setminus p$. Since
$y\notin Z\cup q$, we have $g_y=D_{yz}=0$. Thus pressing $z$ leaves
$y$ adjacent to every vertex of $q$. The component of $t$ contains
all of $q$, in particular a vertex of $p\cap q$ since $p\T q=1$.
This vertex is black, since the colour vector after pressing $z$ is
$q+De_z$ off $z$. This contradicts the all-white reduction applied to
$C(D,g)$ at $z$.
\end{proof}

\subsection{The pressing game conjecture for graphs of arbitrary rank}\label{sec:arbitrary}

In this subsection we allow a successful pressing sequence to leave isolated
white vertices unpressed, as in~\cite[Conjecture~6]{ref5}.

\begin{corollary}\label{cor:arbitrary}
Let $G$ be a black-and-white graph admitting a successful pressing sequence,
and let $r=\operatorname{rank} A(G)$. The graph on its successful pressing
sequences in which $X$ and $Y$ are adjacent if $\LCS(X,Y)\ge r-4$ is connected.
\end{corollary}
\begin{proof}
By Theorem~\ref{thm:pressable} all successful sequences have length $r$.
We use induction on $r$, the case $r=0$ being immediate. Let $x$ be the
first vertex of the sequence we wish to reach. It suffices to reach a
sequence starting with $x$, since we can then apply induction to $Gx$ and
keep $x$ fixed throughout.

We use two observations. First, we can introduce any omitted vertex $z$
that is black or has a neighbour by replacing a single term of a
successful sequence~\cite[Lemma~8]{ref5}. Indeed, consider the last press that
changes the colour of $z$. Such a press exists since $z$ ends up isolated
and white, and a press at a non-neighbour leaves its row unchanged. Thus
immediately after this last colour change the row of $z$ is zero. Just
before the press it therefore coincides with the row of the pressed vertex.
We may press $z$ instead and keep the rest of the sequence unchanged.

Second, all successful sequences with the same vertex set $S$ are
connected by Theorem~\ref{thm:four} applied to the pressable graph $G[S]$.
Indeed, every successful ordering of $G[S]$ is legitimate in $G$ and has
length $r$, so it is successful in $G$ by Theorem~\ref{thm:pressable}.

By the first observation we can reach a sequence containing $x$. Among
all such reachable sequences choose one with vertex set $S$ minimizing
the number of vertices in the union $W$ of the all-white components of
$(Gx)[S\setminus\{x\}]$. Put $U=S\setminus(W\cup\{x\})$. By
Lemma~\ref{lem:white} applied to $G[S]$ and the second observation, we
can reach $\sigma x\rho$, where $\sigma$ orders $W$ and $\rho$ orders $U$.

Suppose $W\ne\varnothing$. Put $B=A(Gx)$ and let $Z$ be the vertices
outside $S$ with a neighbour in $W$ in $B$. The matrix after $\sigma x$
is $B/W$, as we see by eliminating $x$ first in the Schur complement.
The matrix $B[W]$ is nonsingular since $W$ is a union of components
of the full-rank graph $(G[S])x$. Eliminating $W$ in $B$ can change only
edges within $Z$, since $W$ has no other external neighbours and
$B[W]^{-1}$ is alternating (Lemma~\ref{lem:alternating}). In particular
no colour changes.

Some $z\in Z$ has a neighbour in $U$ in $B$. Otherwise no press in
$\rho$ would affect $Z$, so all vertices of $Z$ would already be isolated
and white in $B/W$. Thus $W\cup Z$ would be all-white with no edges to
its complement in $B$. This is impossible since $B[W]$ has an edge and
$x$ can start a successful sequence of $G$.

Apply the first observation to $\rho$ after $\sigma x$, replacing one
vertex of $U$ by $z$. Write $U'$ for the new suffix set. Since
$U'\cap Z=\{z\}$, we have $B[U']=(B/W)[U']$, so $B[U']$ is pressable.
In $B[W\cup U']$ at least one component of $B[W]$ is now joined to a
black vertex through $z$. Hence the union of the all-white components
is a proper subset of $W$, contradicting minimality. Thus $W$ is empty,
so $\sigma x\rho$ starts with $x$, as required.
\end{proof}

\section{Prefix classes}\label{sec:classes}

In the proof of the main theorem it was enough to connect the prefix
classes to one another. In our computations we never found more than two
of them. We now prove this observation, independently of
Theorem~\ref{thm:main}.

\begin{theorem}\label{thm:two}
Every pressable black-and-white graph on at least two vertices has at
most two prefix classes.
\end{theorem}

As before, we speak of the class of a first vertex or of a last vertex,
always specifying its role. One can also describe the prefix classes as
the components of the bipartite graph on copies of $\First(G)$ and
$\Last(G)$, joining $x$ to $t$ if some successful pressing sequence
starts with $x$ and ends with $t$. Indeed, if $PQ$ and $P'Q'$ share
the proper prefix set of $P,P'$, then $PQ'$ is successful by
Lemma~\ref{lem:permute}. This connects the two sequences by a common
first and a common last vertex.

Fix $x\in\First(G)$ and put $B=A/x$. For $t\in\Last(G)$ different
from $x$ write $F_t=F(x,t)$. If the class of $t$ as a last vertex
differs from that of $x$ as a first vertex, then $F_t\ne\varnothing$
by Observation~\ref{obs:ends}. Recall two facts about $F_t$.
Each component of $B[F_t]$ is all-white, is nonsingular and has $t$ as
its only external neighbour in $B$. Moreover, any successful pressing
sequence of $A[F_t]$ can be extended to one ending with $t$, by
\eqref{eq:basic}. For any component $T$ of $B[F_t]$ we can even prescribe
any successful pressing sequence of $A[T]$ as a prefix, by Lemma~\ref{lem:perturb}(b).

\begin{lemma}\label{lem:otherlasts}
For a fixed first vertex $x$, all last vertices different from $x$ whose
classes differ from the class of $x$ belong to a single class, if there
are any.
\end{lemma}
\begin{proof}
Take two such last vertices $t,y$, with $t\ne y$. We look for a
common first vertex of two sequences ending with $t$ and $y$. The two
sets $F_t,F_y$ are either disjoint or one is contained in the other.

\smallskip
\noindent\emph{Case 1. $y\notin F_t$ and $t\notin F_y$.}
Then $F_t$ and $F_y$ are disjoint. Indeed, every component of $B[F_t]$
remains joined to $t$ after deletion of $y$, so an intersection with
$F_y$ would imply $t\in F_y$. There are no edges between $F_t$ and
$F_y$ in $B$. We can therefore press both sets before $x$.
Indeed, $B[F_t\cup F_y]$ is nonsingular alternating and
$A[F_t\cup F_y,x]$ meets every component. By Lemma~\ref{lem:rank}
we may press $F_t\cup F_y$ in $A$, then $x$ since the determinant
on this prefix set is $\det B[F_t\cup F_y]=1$.

The remaining matrix is $B\del(F_t\cup F_y)$. Indeed, eliminating each
removed component in $B$ can change only one diagonal entry and this
change is zero by Lemma~\ref{lem:alternating}. Deleting $t$ now leaves
a pressable graph. To see this, start with the pressable remainder of
$B\del t$ after removing $F_t$. Removing $F_y$ preserves nonsingularity
by the same calculation, removes no black vertex and separates no two
remaining vertices, since $F_y$ is attached only to $y$. Thus we may
finish with $t$, and by symmetry we may finish with $y$ from the same
prefix.

\smallskip
\noindent\emph{Case 2. $y\in F_t$, after interchanging $y,t$ if needed.}
Let $T$ be the component of $B[F_t]$ containing $y$, and put $S=F_y$.
We have $S\subseteq T\setminus\{y\}$. Indeed, $B\del T$ is pressable
by the same removal argument, so no all-white component of $B\del y$
can meet $B\del T$. Let $C=T\setminus S$. The graph $B[C]$ is
connected, since the removed components were attached only to $y$.
Also $|C|\ge2$ since $|T|,|S|$ are even and $y\in C$.

Use \eqref{eq:core} for $(x,t)$, and write $L=B[S]$, $\ell=B[S,y]$.
Choose a first vertex $r$ of $A[S]$. Thus $a_r=1$ and $r$ starts a
sequence ending with $y$. We first try to start $A[T]$ with $r$, as
this gives a sequence starting with $r$ and ending with $t$.

In $A[T]/r$ the subgraph on $S\setminus\{r\}$ is pressable. We need only check that no all-white component is left on $C$.
Put $w=Le_r\ne0$. Since $A[T]=B[T]+a_Ta_T\T$, the subgraph on
$C\setminus\{y\}$ is unchanged from $B$, and each $i\in C\setminus\{y\}$
has column $a_iw$ restricted to $S\setminus\{r\}$ and entry $B_{iy}+\ell_r a_i$
at $y$. Indeed, the column of $r$ on $C$ before the press is
$\ell_r e_y+a_C$. If $\ell_r=1$, then $y$ is black. Each component of
$B[C\setminus\{y\}]$ has a neighbour of $y$ in $B[C]$ and so is now
joined either to $y$ or to $S\setminus\{r\}$. If $\ell_r=0$, the block
on $C$ is $B[C]$ and the column of $y$ on $S\setminus\{r\}$ is
$\ell+a_yw$ restricted to this set. Hence $C$ is joined to
$S\setminus\{r\}$ unless $a$ vanishes on $C\setminus\{y\}$ and
$\ell+a_yw=0$. Since $A[T]/r$ is nonsingular and $\ell\ne0$,
Theorem~\ref{thm:pressable} gives the desired sequence except possibly
when
\[
                     a_C=e_y,\qquad \ell=Le_r .
\]

In this last case we show that the class of $t$ already contains the
first vertex $x$, contrary to hypothesis. Apply \eqref{eq:basic} to
$(x,y)$. The second sequence starts with $x$ and ends with a successful
pressing sequence of $L+\ell\ell\T$. By Lemma~\ref{lem:perturb}(a) its inverse is
$L^{-1}+e_re_r\T$, whose only black vertex is $r$. Hence this sequence
ends with $r$. It remains to show that $y$ can start sequences ending
with $r$ and with $t$.

Put $D=A/y$. Both $D\del r$ and $D\del t$ are nonsingular since $y$
is black and both $r,t$ are possible last vertices. We check the
components of the two graphs together. We have $D[U]=H$ since $A[U,y]=c$, and for
$i\in F_t\setminus\{y\}$ we have
\[
                     D_{ii}=D_{xi}=B_{iy}.
\]
In particular $x$ has black neighbours both in $S\setminus\{r\}$ and
in $C\setminus\{y\}$, since $\ell=Le_r\ne0$, $\ell_r=0$ and $B[C]$
is connected.

Suppose that an all-white component contains $i\in F_t\setminus\{y\}$.
Then $B_{iy}=0$, and for every remaining $j\in F_t\setminus\{y\}$,
\[
                       D_{ij}=B_{ij}+a_i B_{yj}.
\]
Choose a black neighbour $j$ of $x$ on the opposite side, in
$C\setminus\{y\}$ if $i\in S$ and in $S\setminus\{r\}$ otherwise.
Since $B_{ij}=D_{ij}=0$, we get $a_i=0$. Thus every such $i$ keeps
all its edges within the remaining part of $F_t$. Every component of
$B[C\setminus\{y\}]$ contains a neighbour of $y$, and the same holds
for $L$ and $L\del r$. Indeed, $\ell=Le_r$ meets every component of
$L$, so $L$ is connected and each component after deleting $r$ contains
a neighbour of $r$. Finally $a$ meets every component of $B[F_t\setminus T]$.
Thus no such component can meet $F_t\setminus\{y\}$. Nor can it meet
$U$ or contain $x$, since $H$ is pressable and $x$ has a black neighbour.
Only $t$ could remain, and an isolated white vertex contradicts nonsingularity. Thus $y$ can start both sequences, as claimed.
\end{proof}

\begin{proof}[Proof of Theorem~\ref{thm:two}]
Suppose there are at least three classes. By Lemma~\ref{lem:otherlasts},
for each first vertex $x$, all classes other than its own, with at most
one exception, have $x$ as their only last vertex. Since no two classes
can have the same last vertex, there are exactly three classes and each
first vertex occurs as the unique last vertex of another class. Thus
there are at most three first vertices, and there must be one per class.
The same three vertices are also the only last vertices. Since a sequence
cannot start and end with the same vertex, we can name the three vertices
$x,w,t$ so that the only first--last pairs are
\[
                     (x,w),\qquad(w,t),\qquad(t,x).
\]

Consider $F_t=F(x,t)$. By \eqref{eq:basic}, some sequence ending with
$t$ starts in $F_t$, so $w\in F_t$. Hence $w$ is white after pressing
$x$ and $A_{xw}=1$. Cycling $x,w,t$ shows that they are pairwise
adjacent and that $x$ belongs to an all-white component of $(A/t)\del w$.
For $v\in F_t\setminus\{w\}$ we have $A_{vv}=A_{xv}$, whence
\[
          (A/t)_{xv}=A_{xv}+A_{tv}=(A/t)_{vv}=b_v .
\]
This is zero since $x$ lies in an all-white component there. Also
$b_w=A_{wt}+A_{wx}A_{xt}=0$. This contradicts the fact that $b$ meets
every component of $B[F_t]$.
\end{proof}

\section{Computational verification}\label{sec:check}

We implemented the pressing game and checked Theorems~\ref{thm:main}
and~\ref{thm:two} by computer. The code is available as supplementary
material in \nolinkurl{reversal_scenarios_checks.py}. All checks described
below hold without exception, and all random choices use a fixed seed.

\paragraph{Exhaustive check for at most seven vertices.}
For $n\le7$ we took every graph up to isomorphism with each of its $2^n$
colourings, kept the pressable ones, and computed the number of their
successful pressing sequences and their prefix classes. We generated the
graphs by adding a vertex in every possible way to the representatives of
the preceding order and identifying isomorphic graphs. Colourings equivalent
under an automorphism are counted separately.

\begin{table}[htb]
\centering
\small
\begin{tabular}{rrrrrr}
\toprule
$n$ & graphs & coloured graphs & pressable & successful sequences & two prefix classes\\
\midrule
1 & 1 & 2 & 1 & 1 & 0\\
2 & 2 & 8 & 3 & 4 & 1\\
3 & 4 & 32 & 11 & 24 & 0\\
4 & 11 & 176 & 56 & 264 & 22\\
5 & 34 & 1\,088 & 349 & 4\,080 & 3\\
6 & 156 & 9\,984 & 3\,303 & 112\,320 & 99\\
7 & 1\,044 & 133\,632 & 46\,530 & 5\,261\,760 & 21\\
\bottomrule
\end{tabular}
\caption{Exhaustive verification. The last column counts pressable coloured
graphs with two prefix classes. None had more than two, and $\Rgraph(G)$
was connected in every case.}
\label{tab:check}
\end{table}

By Lemma~\ref{lem:principal}, successful pressing sequences correspond to
paths from $\varnothing$ to $V$ that add one vertex at a time and visit
only sets $S$ with $\det A[S]=1$. We counted these paths and determined
which sets lie on such paths by working forwards from $\varnothing$ and
backwards from $V$. For each nonempty proper set on a path we identified
all possible first vertices of paths reaching it. Taking the transitive
closure gives exactly the prefix classes of Definition~\ref{def:classes}.

By Lemma~\ref{lem:link}, if Theorem~\ref{thm:main} holds for all graphs
with fewer vertices, then $\Rgraph(G)$ is connected if and only if the
prefix classes are connected to each other by the perturbations
(i)--(iii). Since we process the sizes in increasing order, this test
is exact. For graphs with two classes we enumerated the successful pressing
sequences. It suffices to test perturbations of the whole sequence, since
a perturbation of a proper interval preserves a proper prefix set. To test
(iii) we used that after pressing a prefix with vertex set $S$, the colour
of an unpressed vertex $v$ is $\det A[S\cup\{v\}]$. Complementary minors
give the same test in the reverse direction.

\paragraph{The counterexample for 3.}
For the permutation of Figure~\ref{fig:sharp}, we enumerated all shortest
reversal sorting scenarios by depth-first search over reversals that increase
the number of cycles; there are exactly four of them, matching the four
successful pressing sequences of the simplified overlap graph. The graph
with edges $\LCS\ge n-3$ on them has two components, while $\M(G)$ and
$\M_4(G)$ are connected.

\paragraph{Permutations from the infinite site model.}
For 400 random permutations from the infinite site model (obtained by
applying 2 to 4 random reversals with pairwise disjoint sets of extremities
to the identity of length at most 9), the shortest reversal sorting scenarios
coincided with the successful pressing sequences of the simplified overlap
graph (Theorem~\ref{thm:bijection}).

\clearpage
\section{Discussion and conclusions}\label{sec:discussion}

We studied a Markov chain on the most parsimonious reversal sorting scenarios
of permutations from the infinite site model whose proposals move at most
two reversals and one block of at most two consecutive reversals. We proved
that this chain is irreducible (Corollary~\ref{cor:chain}). The proof works
for the successful pressing sequences of every pressable black-and-white
graph. This proves the 4-reversal conjecture for these graphs, together with
its stronger form (Theorems~\ref{thm:four} and~\ref{thm:small}). The example
of Figure~\ref{fig:sharp} shows that 4 cannot be replaced by 3, even for
permutations from the infinite site model.

Several questions remain.\nopagebreak[4]
\begin{itemize}
\item Our proof does not give a polynomial bound on the diameter of $\M(G)$.
We conjecture that the diameter is polynomial in the number of vertices.
Does the same hold for $\M_s(G)$ or even for $\Rgraph(G)$?

\item It would be interesting to extend the results to hurdle-free
permutations that are not from the infinite site model, where the graph
of desire and reality contains longer cycles, and to permutations with
hurdles.

\item Proving rapid mixing of the chain remains open. The Metropolis--Hastings ratio
for the uniform distribution is one, but this gives no bound on how often a
proposal is successful or on how many transitions there are between two
large sets of scenarios.
\end{itemize}
\section*{Declaration of generative AI and AI-assisted technologies in the manuscript preparation process}

This project started in the summer of 2022 as an undergraduate research project
in the Budapest Semesters in Mathematics (BSM) program, where the problem was set
up and several partial results were obtained. The proofs were completed in
December 2026 with the help of the AI models Claude Opus 5.5 (Anthropic) and
Astra (OpenAI, used through ChatGPT). The models were used to propose and draft
proofs, to check every argument line by line, and to test the arguments by
computer. Some earlier AI-generated drafts contained incorrect arguments; these
were found during this checking and replaced. As an independent test, the
argument of Sections 4--6 was implemented as a computer program, which produced
an explicit joining perturbation for every graph with two prefix classes on at
most eight vertices, and Theorems 2.19, 2.20 and 7.1 were verified by computer
for all graphs with at most eight vertices. The authors have checked all proofs
and take full responsibility for the content of this paper.

We are posting this manuscript on arXiv on 28 December 2026, the day on which a
closely related preprint by Ziegler~\cite{ziegler} appeared on Hexagon. That
preprint proves the pressing game conjecture of Bixby, Flint and
Mikl\'os~\cite{ref5}: any two successful pressing sequences of length
$r$ are connected by a chain of successful pressing sequences in which
consecutive sequences have a common subsequence of length at least $r-4$, and the
constant four cannot be improved. It also reports a formalisation in Lean~4. Our
results were obtained independently. For graphs of full rank, which are the
graphs arising from sorting by reversals, they are stronger: moving at most two
vertices and one block of at most two vertices suffices
(Theorem~2.19), which implies the radius-four statement; the perturbations
(i)--(iii) give an irreducible Markov chain with $14\binom{n}{2}$ proposal
descriptions and Metropolis--Hastings ratio one (Corollary~2.21); and the
successful pressing sequences form at most two prefix classes (Theorem~7.1). The
pressing game conjecture for graphs of arbitrary rank also follows from our
results (Corollary~6.3).

\end{document}